\documentclass[a4paper,10pt]{article}

\usepackage[utf8]{inputenc}
\usepackage{amsmath,amssymb,amsthm}
\usepackage[colorlinks, citecolor=blue]{hyperref}

\newtheorem{theorem}{Theorem}[section]
\newtheorem{lemma}[theorem]{Lemma}

\newtheorem{corollary}[theorem]{Corollary}
\newtheorem{proposition}[theorem]{Proposition}
\newtheorem*{theoremA}{Theorem A}

\theoremstyle{definition}

\theoremstyle{remark}

\newcommand{\R}{\mathbb{R}}
\newcommand{\C}{\mathbb{C}}

\DeclareMathOperator{\Tr}{tr}

\newcommand{\hook}{\lrcorner\,}         

\newcommand{\dfn}[1]{\emph{#1}}         
\newcommand{\abs}[1]{\left\vert#1\right\vert}
\newcommand{\norm}[1]{\left\Vert#1\right\Vert}
\newcommand{\eps}{\varepsilon}

\newcommand{\db}{\bar\partial}
\newcommand{\Spos}{\mathcal S}
\newcommand{\Lr}{\Lambda^{1,1}_{\R}}
\newcommand{\ac}{\mathrm{ac}}
\newcommand{\sing}{\mathrm{sing}}
\newcommand{\re}{\operatorname{Re}}
\newcommand{\loss}{\mathcal L}
\newcommand{\one}{\mathbf 1}
\newcommand{\ALm}{A_{L,\rho}}

\newcounter{step}
\newcommand{\step}{\par\medskip\noindent\refstepcounter{step}%
  \textit{Step \thestep.}\enspace\ignorespaces}
\title{Pluriclosed and balanced metrics on compact complex manifolds}
\author{Diego Conti and Luigi Marigliano}
\begin{document}
\maketitle
\begin{abstract}
We prove the Fino--Vezzoni conjecture: a compact complex manifold admitting a pluriclosed metric and a balanced metric is Kähler. We show that the total volume is bounded in the Aeppli class of the pluriclosed metric and we
construct measurable maximizers for any prescribed volume form. We also construct a closed positive $(1,1)$-current whose absolutely continuous part has positive total volume. The bound and the existence of this current imply that the manifold belongs to the Fujiki class $\mathcal C$, by a criterion of Boucksom, Guedj and Lu. A theorem of Chiose then gives the conclusion.
\end{abstract}

\renewcommand{\thefootnote}{\fnsymbol{footnote}}
\footnotetext{\emph{MSC class 2020}: \emph{Primary} 53C55; \emph{Secondary} 32J27, 32U40.}
\renewcommand{\thefootnote}{\arabic{footnote}}

Among Hermitian metrics on complex manifolds of dimension $n$, several generalizations of the K\"ahler condition appear. In particular, a metric $\omega_0$ is \dfn{pluriclosed}, or SKT, if $\partial\db\omega_0=0$, whilst $\gamma$ is \dfn{balanced} if $d(\gamma^{n-1})=0$. Pluriclosed metrics occur in the supersymmetric sigma models of Gates, Hull and Roček \cite{GHR} and in Bismut's local index theorem \cite{B}. The balanced condition was already studied by Apte \cite{Ap} and Gauduchon \cite{G}, and owes its present name to Michelsohn \cite{M}.

A conjecture of Fino and Vezzoni states that a compact complex manifold carrying both kinds of metric must be Kähler (\cite[Problem~3]{FV}). Since its formulation, the conjecture has been proved in several cases: twistor spaces of compact anti-self-dual four-manifolds (\cite[Theorem~1.1]{V}), compact quotients of homogeneous complex manifolds with compact isotropy by discrete subgroups (\cite[Theorem~C]{K}, which includes the nilmanifolds treated in \cite{FV2}), and compact manifolds admitting a Hermitian connection with parallel torsion (\cite[Theorem~1.2]{CZ1}); we refer to the survey \cite{Z} for others. Of special relevance to us is Chiose's proof for the case of the Fujiki class $\mathcal C$, which will be  used below. Very recently, a proof in dimension three was given by Ren and Tang (\cite[Theorem~1.1 and Corollary~1.2]{RT}), and in every dimension by Chen and Zheng (\cite[Theorem~1]{CZ}). We give an independent proof, and obtain:
\begin{theoremA}
  \label{thmA}
Let $X$ be a compact complex manifold admitting a pluriclosed metric and a possibly different balanced metric. Then $X$ is Kähler.
\end{theoremA}
Our proof and that of Chen and Zheng share the variational strategy, the prescription of the volume form and the passage through a closed positive current; however, the functional is different, and in place of the pluriclosed flow of Streets and Tian \cite{ST} we impose a pointwise bound on the metrics and compare the resulting maximizer with its local translates.

In dimension two balanced metrics are Kähler, and the conjecture is trivially satisfied; accordingly, we will assume through the paper that $X$ is connected of dimension $n\ge3$, with a pluriclosed metric $\omega_0$ and a balanced metric $\gamma$. We rescale $\gamma$ by a positive constant so that $\int_X\gamma^n=1$.  The smooth positive representatives of the Aeppli class of $\omega_0$ constitute the set
\[
 \Spos=\{\omega=\omega_0+\partial v+\db\bar v>0\mid v\in\Omega^{0,1}(X)\}.
\]
By Chiose's theorem (\cite[Theorem~0.2]{Ch}), a compact complex manifold in the \dfn{Fujiki class $\mathcal C$} (that is, bimeromorphic to a compact Kähler manifold) admitting a pluriclosed metric is Kähler. We shall use a criterion for membership in the Fujiki class $\mathcal C$, Lemma~\ref{lemma:fujiki},  adapting a result of  Boucksom, Guedj and Lu (\cite{BGL}), which requires a bound on the integral of $\omega^n$ on $\Spos$ and a closed positive $(1,1)$-current whose absolutely continuous part has positive top-power integral.

The variational approach is motivated by the following observation (see \cite[Corollaries~3.6 and~3.7]{DP} for Hermitian-symplectic metrics in dimension three, and \cite[Remark~2.2]{K}). Suppose that the volume attains its maximum on $\mathcal S$ at a smooth metric $\omega$. Since $\mathcal S$ is open in its affine space, the first variation vanishes: for every $(0,1)$-form $v$ we have
\[
 0=n\int_X(\partial v+\db\bar v)\wedge\omega^{n-1}.
\]
Testing also with $iv$ and integrating by parts gives $d(\omega^{n-1})=0$, making $\omega$ both balanced and pluriclosed, hence Kähler (\cite[Remark~1]{AI}). In general, however, we do not know that a maximizer exists, and must argue with maximizing sequences.

We prescribe the volume form as well as maximizing the volume. In a fixed Kähler class the total volume is constant, and by the Calabi--Yau theorem each volume form with that total volume is the top power of a unique Kähler representative. On $\Spos$ the volume varies, and we look for an analogous statement at the supremum: given a smooth positive function $\rho$ with $\int_X\rho\,\gamma^n=1$, we seek
\[
 \omega^n=V\rho\,\gamma^n,\qquad V=\sup_{\omega\in\Spos}\int_X\omega^n ,
\]
where $\omega$ is a measurable limit of elements of $\Spos$. At the outset we do not know that $V$ is finite, nor that the same constant works for every $\rho$. Both will follow by comparing the solutions for different $\rho$; a particular choice of $\rho$ will then give the closed current.

We look for this $\omega$ by maximizing a functional. For $\omega\in\Spos$ write $r=\omega^n/(\rho\,\gamma^n)$ and
\[
 \mathcal M_\rho(\omega)=-\frac1n\int_X r^{-n}\rho\,\gamma^n .
\]
Since $\rho\,\gamma^n$ is a probability measure and $t\mapsto-t^{-n}/n$ is increasing and strictly concave, Jensen's inequality gives
\[
 \mathcal M_\rho(\omega)\le-\frac1n\left(\int_X\omega^n\right)^{-n}
 \le-\frac1n V^{-n},
\]
where the last bound is zero if $V=+\infty$. Equality holds in the first inequality when $r$ is constant, and in the second when $\int_X\omega^n=V$. Thus $\omega$ attains the bound if and only if $\omega^n=V\rho\,\gamma^n$.

Other functions of $r$ have been used on Aeppli classes, in particular $r^{1/2}$ for Aeppli classes of positive Bott--Chern algebroids in \cite{GRST}, and $\log r$ in \cite{CZ}. Our choice of $\mathcal M_\rho$ rests on three properties. First, it is strictly concave in the metric, which allows us to use convex separation and singles out the limit of maximizing sequences under a pointwise bound. Secondly, whilst a small determinant contributes little to the volume, the integrand of $\mathcal M_\rho$ tends to $-\infty$ as the metric degenerates, at a rate adapted to the dimension: a ball of radius $s$ has volume of order $s^{2n}$, so by Jensen's inequality the integrability of $r^{-n}$ makes the mean of $r$ on such a ball large compared with $s^2$. This is the order of the error when a limit of maximizing sequences is compared with its translates at distance up to $s$, and it prevents the first variation at the limit from acquiring a singular part. Thirdly, at a smooth maximizer the Euler--Lagrange equation is $d(r^{-(n+1)}\omega^{n-1})=0$ and, $\omega$ being pluriclosed, an integration by parts shows that it is Kähler, whatever the exponent. Our limits may degenerate, so we must cut off where $r$ is small; the cutoff contributes at most $(n-1)/(n+1)$ times the integral of the squared torsion which we are estimating, and can be absorbed because this factor is less than one.

A limit of maximizing sequences need not be smooth, and we study it by comparing it with its translates in a chart. For this it must be bounded, so we first restrict the problem to
\[
 \Spos_L=\{\omega\in\Spos\mid|\omega|_\gamma<L\},
\]
where $|\omega|_\gamma$ is the pointwise norm of $\omega$ relative to $\gamma$. For large $L$, maximizing sequences in $\Spos_L$ converge in measure to a bounded form $\ALm$ (Lemma~\ref{lemma:capped}). The Aeppli constraint and the pointwise bound introduce two Lagrange multipliers, a closed current of order zero and a positive measure carried by the set where $|\ALm|_\gamma=L$ (Section~\ref{sec:variational}). Since $\ALm$ is bounded, its translates can be averaged against these currents. The comparison gives Sobolev regularity of $\ALm$, the vanishing of the singular part of the first variation, and the Euler--Lagrange equation almost everywhere on $\{\Tr_\gamma\ALm<L\}$, where the norm bound is strict (Section~\ref{sec:translations}).

These estimates grow with $L$, and one of the main analytical difficulties is to remove the bound. In Section~\ref{sec:reciprocal} we obtain estimates uniform in $L$ for the derivative of $\ALm$ on sets of bounded trace and for the logarithmic derivative of the trace on its level sets. Up to this point $\gamma$ could be any Hermitian metric. Balancedness enters in Section~\ref{sec:volume}, where we let $L$ tend to infinity: since $\int_X\Tr_\gamma\omega\,\gamma^n$ is then constant on $\Spos$, the set where the trace of $\ALm$ is large has small volume, uniformly in $L$. The forms $\ALm$ converge in measure to a form $A_\rho$. The torsion estimate described above shows that $A_\rho^n/(\rho\,\gamma^n)$ is constant, and comparing different $\rho$ shows that the constant is $V$. Thus for every smooth $\rho$ we obtain a measurable form $A_\rho$ with
\[
 A_\rho^n=V\rho\,\gamma^n\quad\text{almost everywhere},\qquad V<\infty.
\]
It remains to produce the closed current. The natural candidate is $A_\rho$: its torsion vanishes almost everywhere, in the sense of truncations (Proposition~\ref{prop:density}). However, for a cutoff $\chi$ in the trace $t=\Tr_\gamma A_\rho$,
\[
 d(\chi A_\rho)=d\chi\wedge A_\rho+\chi\,dA_\rho ,
\]
and whilst the second term vanishes, $A_\rho$ is large where $d\chi$ is supported, so for a general $\rho$ the first term is not small.

We therefore prescribe the volume form a second time, letting $\rho$ depend on the solution. For $M\ge2$ let $b_M$ be the bounded function with $1/b_M(t)=1/(1+t)+1/M$. In Section~\ref{sec:density} we extend the construction of $A_\rho$ to measurable $\rho$ bounded above and away from zero with $\log\rho\in W^{1,2}$, and in Section~\ref{sec:current} a fixed point argument gives such a $\rho$ proportional to $b_M(\Tr_\gamma A_\rho)$ (Lemma~\ref{lemma:choice}). Cutting off in $\log b_M(t)$ makes $d\chi$ a multiple of $d\log\rho$, which the weighted trace inequality of Lemma~\ref{lemma:weak} controls; balancedness enters a second time in the integration by parts giving this inequality. The resulting bound for $d(\chi A_\rho)$ in $L^1$ is of order $(\log M)^{-1/2}$, so as $M$ tends to infinity a weak limit $T$ of the cut-off forms is closed. The prescribed volume form keeps the determinant of the cut-off forms away from zero where the trace is bounded, so the absolutely continuous part $T_{\ac}$ satisfies $\int_X(T_{\ac})^n>0$ (Proposition~\ref{prop:current}). Using this and the bound $V<\infty$, Lemma~\ref{lemma:fujiki} shows that the result of Boucksom, Guedj and Lu applies (\cite{BGL}), and $X$ is in the Fujiki class $\mathcal C$; Chiose's theorem (\cite{Ch}) gives the Kähler condition.

\medskip
\noindent\textbf{Acknowledgments}. This paper was written as part of the second author's PhD thesis at University of Pisa, under the first author's supervision. The authors acknowledge Gruppo Nazionale per le Strutture Algebriche, Geometriche e le loro Applicazioni (GNSAGA) of Istituto Nazionale di Alta Matematica (INdAM), the MIUR Excellence Department Project CUP I57G22000700001 awarded to the Department of Mathematics, University of Pisa, and  the ChatGPT for Academic Researchers programme.

\section{The variational problem}
\label{sec:variational}
Throughout the paper, $\rho$ denotes a positive function with $\int_X\rho\,\gamma^n=1$; unless otherwise stated, we assume $\rho$ to be smooth. For a positive Hermitian form $b$ at $x\in X$, set
\[
 m(b)=\left(\frac{b^n}{\rho(x)\gamma^n(x)}\right)^{-n}.
\]
We denote by $\Lr$ the bundle of real $(1,1)$-forms, which we identify with Hermitian forms on $T^{1,0}X$. A positive Hermitian form $b$ at a point $x$ induces a Hermitian inner product $\langle\,,\rangle_b$ on forms and tensors, linear in the first argument and taking real values on real $(1,1)$-forms; $\langle\,,\rangle_b$ induces a norm $|\cdot|_b$ and a trace $\Tr_b$ on $(1,1)$-forms, so that
\[
 nb'\wedge b^{n-1}=\Tr_b b'\,b^n,\qquad
 \Tr_b(i\alpha\wedge\bar\alpha')=\langle\alpha,\alpha'\rangle_b
\]
for $(1,1)$-forms $b'$ and $(1,0)$-forms $\alpha,\alpha'$.  If $b'$ is another positive Hermitian form, $b^{-1}b'$ denotes the endomorphism of $T_x^{1,0}X$ representing $b'$ relative to $b$. Its eigenvalues are positive, and for a function $\Phi\colon\R_+\to\R$ we write $\Tr\Phi(b^{-1}b')$ for the sum of the values of $\Phi$ on them. With this notation, the Hessian of $m/n$ at $b$ in a Hermitian direction $w$ is
\begin{equation}\label{eqn:hessian}
 m(b)\big(|w|_b^2+n(\Tr_b w)^2\big),
\end{equation}
so $m$ is strictly convex on the positive Hermitian forms at $x$.

For a positive $(1,1)$-form $\beta$ we write $m(\beta)(x)=m(\beta(x))$. On $\Spos$ we consider the functional
\[
 \mathcal M_\rho(\omega)=-\frac1n\int_X m(\omega)\,\rho\,\gamma^n .
\]
The same formula defines $\mathcal M_\rho$ on continuous positive $(1,1)$-forms, where it is strictly concave because $m$ is strictly convex. Suppose that $\mathcal M_\rho$ attains its maximum at a smooth form $\omega\in\Spos$. Writing $r=\omega^n/(\rho\,\gamma^n)$, we have, for every real $(1,1)$-form $\beta$,
\[
 (d\mathcal M_\rho)_\omega(\beta)=\int_X \beta\wedge P,\qquad
 P=n r^{-(n+1)}\omega^{n-1},
\]
since the variation of $\omega^n$ is $n \beta\wedge\omega^{n-1}$. The admissible variations are $\partial v+\db\bar v$, so the Euler--Lagrange equation is $dP=0$. Thus the differential itself supplies the closed Lagrange multiplier $Y=P$ for the Aeppli constraint. Differentiating $r^{-(n+1)}\omega^{n-1}$ by $\partial$ gives
\[
 \big((n-1)\partial\omega-(n+1)\partial\log r\wedge\omega\big)
 \wedge\omega^{n-2}=0 .
\]
Thus the form in parentheses is primitive, i.e. annihilated by the adjoint $\Lambda_\omega$ of wedge product with $\omega$. Since $\Lambda_\omega(\alpha\wedge\omega)=(n-1)\alpha$ on $(1,0)$-forms,
we obtain
\[
 \Lambda_\omega\partial\omega=(n+1)\partial\log r .
\]

Let $\nabla$ be the Chern connection of $\gamma$. Fix a constant $L$ with
\[
 L\ge L_0(\rho)=\max\{2\max|\omega_0|_\gamma,\
 1+\norm{d\log\rho}_{L^\infty(\gamma^n)}^2+\norm{\nabla d\log\rho}_{L^\infty(\gamma^n)}\},
\]
where the differential $d\log\rho$ and its covariant derivative are measured with $\gamma$; the second bound is only needed from Lemma~\ref{lemma:ball} on.
We restrict $\mathcal M_\rho$ to $\Spos_L =\{\omega\in\Spos\mid|\omega|_\gamma<L\},$ and set
\[
 s_L=\sup_{\Spos_L}\mathcal M_\rho .
\]
A sequence in $\Spos_L$ is \dfn{maximizing} if $\mathcal M_\rho$ tends to $s_L$ along it. 

A real $(n-1,n-1)$-current $Y$ of order zero is a continuous linear functional on the continuous sections of $\Lr$ with the $C^0$ norm, that is, a Radon measure with values in the dual bundle. For a bounded Borel section $\beta$ of $\Lr$, we denote by $\beta\wedge Y$ the scalar measure $f\mapsto Y(f\beta)$. Let $\nu$ be a positive measure dominating these scalar measures. The quotient $Y/\nu$ is then a section of the dual bundle, defined almost everywhere for $\nu$, such that $\beta\wedge Y$ has density $(Y/\nu)(\beta)$ with respect to $\nu$. The \dfn{variation} of $Y$ is the positive measure
\[
 |Y|_\gamma=\left|\frac{Y}{\nu}\right|_\gamma\nu,
\]
the total variation with respect to the norm dual to $|\cdot|_\gamma$; it does not depend on $\nu$. We say that $Y$ is \dfn{positive} if $\beta\wedge Y$ is a positive measure for every semipositive $\beta$; the \dfn{mass of $Y$ with respect to $\gamma$} is then $\norm Y=\int_X\gamma\wedge Y$, and $|Y|_\gamma\le\gamma\wedge Y$. The Lebesgue decomposition of $|Y|_\gamma$ gives a unique decomposition
\[
 Y=Y_{\ac}+Y_{\sing},\qquad Y_{\ac}\ll\gamma^n,\qquad Y_{\sing}\perp\gamma^n .
\]
Unless otherwise specified, conditions stated ``almost everywhere'' are with reference to $\gamma^n$.

Without assuming a smooth maximizer, we obtain the multiplier on the Aeppli class by separation. For closed $Y$, Stokes' theorem gives
\[
 \int_X(\beta-\omega_0)\wedge Y=0, \qquad \beta\in\Spos.
\]
Subtracting this integral from $\mathcal M_\rho(\beta)$ therefore leaves its value unchanged on $\Spos_L$. Let $\mathcal U$ be the set of continuous positive $(1,1)$-forms $\beta$ with $|\beta|_\gamma<L$, not necessarily in the Aeppli class of $\omega_0$. We choose $Y$ so that allowing all $\beta\in\mathcal U$ does not increase the supremum of the modified functional:
\begin{lemma}\label{lemma:sep}
There exists a closed real $(n-1,n-1)$-current $Y$ of order zero such that
\begin{equation}\label{eqn:separation}
 \mathcal M_\rho(\beta)-\int_X \beta\wedge Y\le s_L-\int_X\omega_0\wedge Y
\end{equation}
for every $\beta\in\mathcal U$.
\end{lemma}
\begin{proof}
In the product of the space of continuous sections of $\Lr$ with $\R$, the set
\[
 \{(\beta,s)\mid \beta\in\mathcal U,\ s<\mathcal M_\rho(\beta)\}
\]
is open and convex. It is disjoint from the affine space of the pairs $(\omega_0+\partial v+\db\bar v,s_L)$ with $v$ smooth. The Hahn--Banach separation theorem gives a nonzero continuous linear functional $(\beta,s)\mapsto as-Y(\beta)$ bounded above on the first set by its values on the second. Since $s$ is unbounded below on the first set, $a$ is nonnegative. If $a$ vanished, $-Y(\beta)$ would have a maximum at $\beta=\omega_0$; since $\omega_0$ is in the interior of $\mathcal U$, this implies $Y=0$, which is absurd. Normalizing $a$ to one, we obtain a real current $Y$ of order zero satisfying \eqref{eqn:separation}. The functional is bounded below on the affine space, hence constant, and testing with $v,iv$ shows that $Y$ is closed.
\end{proof}

Let $Y$ be a closed real current of order zero satisfying \eqref{eqn:separation}, and let $\nu=\rho\,\gamma^n+|Y|_\gamma$. For a continuous section $\beta$ of $\Lr$ we write $\beta(x)$ for its value at $x$, and $b$ denotes a positive Hermitian form at $x$. The left-hand side of \eqref{eqn:separation} is $\int g_\beta\,\nu$, where
\[
 g_\beta(x)=g(x,\beta(x)),\qquad
 g(x,b)=-\frac{m(b)}n\,\frac{\rho\,\gamma^n}{\nu}(x)-\frac{Y}{\nu}(x)(b).
\]
Let
\[
 \mathcal U_x=\{b\in\Lambda^{1,1}_{\R,x}\mid b>0,\ |b|_{\gamma}<L\},
 \qquad g_{\mathcal U}(x)=\sup_{b\in\mathcal U_x}g(x,b).
\]
We obtain a measurable maximizer by taking the limit of a maximizing sequence; pairing with the singular part of a current requires a representative of this class, which we choose in Proposition~\ref{prop:decomposition}.
\begin{lemma}\label{lemma:capped}
Let $\omega_j$ be a maximizing sequence. Then the functions $g_{\omega_j}$ converge to $g_{\mathcal U}$ in $L^1(\nu)$ and $\omega_j$ converges in measure to a measurable section $A_L$ of $\Lr$, independent of the chosen sequence, satisfying:
\begin{itemize}
\item $|A_L|_\gamma\le L$;
\item  $A_L>0$ almost everywhere;
\item $\partial\overline\partial A_L=0$ in the sense of distributions;
\item $\mathcal M_\rho(A_L)=s_L$;
\item $A_L(x)$ is the unique maximizer of $g(x,\cdot)$ among the positive definite $b$ with $|b|_\gamma\le L$ at almost every $x$;
\item  $\omega_j\wedge Y_{\ac}\to A_L\wedge Y_{\ac}$ in total variation.
\end{itemize} 
\end{lemma}
\begin{proof}
Fix $L$ and $\rho$, and put
\[
 \bar s=s_L-\int_X\omega_0\wedge Y .
\]
We prove the first assertion together with the interchange of the supremum and the integral:
\begin{equation}\label{eqn:interchange}
 \sup_{\beta\in\mathcal U}\int g_\beta\,\nu=\int g_{\mathcal U}\,\nu=\bar s .
\end{equation}
The first step is to blend two competitors: for $\beta,\beta'\in\mathcal U$,
\begin{equation}\label{eqn:two}
 \int\max(g_\beta,g_{\beta'})\,\nu\le\bar s .
\end{equation}
By convexity of $\mathcal U$, concavity of $g(x,\cdot)$ and \eqref{eqn:separation},
\[
 \int\big(f\,g_\beta+(1-f)\,g_{\beta'}\big)\,\nu\le\bar s
\]
for every continuous $f\colon X\to[0,1]$. Since $g_\beta,g_{\beta'}$ are bounded, the inequality extends by $L^1(\nu)$-density to every measurable $f\colon X\to[0,1]$. Taking $f=\mathbf 1_{\{g_\beta>g_{\beta'}\}}$ gives \eqref{eqn:two}.

Now let $\omega_j$ be a maximizing sequence and put
\[
 \eps_j=\bar s-\int g_{\omega_j}\,\nu=s_L-\mathcal M_\rho(\omega_j),
\]
so that $\eps_j$ tends to zero. Since
\[
 \max(g_\beta,g_{\omega_j})=g_{\omega_j}+(g_\beta-g_{\omega_j})_+ ,
\]
\eqref{eqn:two} gives
\[
 \int(g_\beta-g_{\omega_j})_+\,\nu\le\eps_j\qquad \beta\in\mathcal U.
\]
Taking $\beta=\omega_k$, and then exchanging $j$ and $k$, we obtain
\[
 \norm{g_{\omega_j}-g_{\omega_k}}_{L^1(\nu)}\le\eps_j+\eps_k .
\]
Thus $g_{\omega_j}$ converges in $L^1(\nu)$ to a function $\bar g$ with integral $\bar s$, and the bound on $(g_\beta-g_{\omega_j})_+$ shows that $\bar g\ge g_\beta$ $\nu$-almost everywhere for each $\beta\in\mathcal U$. To compare $\bar g$ with $g_{\mathcal U}$, choose a countable dense subset $\{\beta_i\}$ of $\mathcal U$ in the $C^0$ topology. Its values at $x$ are dense in $\mathcal U_x$, since by convexity every element of $\mathcal U_x$ extends to a form in $\mathcal U$. Since $g(x,\cdot)$ is continuous on $\mathcal U_x$, the supremum of the $g_{\beta_i}$ is $g_{\mathcal U}$, so $\bar g\ge g_{\mathcal U}$ $\nu$-almost everywhere. On the other hand $g_{\omega_j}\le g_{\mathcal U}$ everywhere. Hence $\bar g$ and $g_{\mathcal U}$ agree $\nu$-almost everywhere, which proves the convergence. In \eqref{eqn:interchange}, the second equality is the value of the integral of $\bar g$; the supremum is at most $\bar s$ by \eqref{eqn:separation} and at least $\lim\int g_{\omega_j}\,\nu$.

At almost every point $x$, $(\rho\,\gamma^n)/\nu$ is positive and $Y/\nu$ has norm at most one. The closure of $\mathcal U_x$ is the compact set of the semipositive $b$ with $|b|_\gamma\le L$, on which the linear term $(Y/\nu)(x)(b)$ of $g(x,b)$ is bounded. The other term is continuous and strictly concave on the positive definite forms, by the formula \eqref{eqn:hessian} for the Hessian of $m/n$, and tends to $-\infty$ as the form degenerates. We extend $g(x,\cdot)$ to the closure by $-\infty$ on the forms which are not positive definite. The extension is upper semicontinuous, and its supremum is still $g_{\mathcal U}(x)$, by continuity at the positive definite forms of norm $L$. Hence it attains $g_{\mathcal U}(x)$, at a positive definite form since $g_{\mathcal U}(x)$ is finite; this form $A_L(x)$ is unique by strict concavity. If $g(x,\cdot)$ tends to $g_{\mathcal U}(x)$ along a sequence in $\mathcal U_x$, every cluster point $b$ of the sequence satisfies $g(x,b)\ge g_{\mathcal U}(x)$ by upper semicontinuity, so it equals $A_L(x)$; by compactness, the sequence converges to $A_L(x)$.

By $L^1(\nu)$ convergence, every subsequence of $g_{\omega_j}$ has a further subsequence converging $\nu$-almost everywhere to $g_{\mathcal U}$. In particular the convergence holds almost everywhere, so along this subsequence the forms converge to $A_L$ almost everywhere. Thus $A_L$ is measurable and the full sequence converges to $A_L$ in measure. For two choices of $Y$ we can take the same maximizing sequence of forms $\omega_j$. Its limit in measure is unique up to null sets, so the class of $A_L$ is independent of $Y$. The bound $|\omega_j|_\gamma<L$ gives convergence in $L^1$, hence $A_L$ is pluriclosed in the sense of distributions.

The same bound and $Y_{\ac}\ll\rho\,\gamma^n$ give the last assertion, $\omega_j\wedge Y_{\ac}\to A_L\wedge Y_{\ac}$ in total variation. Since $\rho\,\gamma^n$ and $\gamma^n$ have the same null sets, the absolutely continuous part of $\nu$ is $\rho\,\gamma^n+|Y_{\ac}|_\gamma$. On it, the convergence of $g_{\omega_j}$ therefore gives convergence of $m(\omega_j)\,\rho\,\gamma^n$ in total variation. The limit is $m(A_L)\,\rho\,\gamma^n$, since $m(\omega_j)\to m(A_L)$ in measure. Thus $m(A_L)\,\rho\,\gamma^n$ is finite and $\mathcal M_\rho(A_L)=s_L$.
\end{proof}

The measure
\[
 \tau_L=m(A_L)\,\rho\,\gamma^n=\left(\frac{A_L^n}{\rho\,\gamma^n}\right)^{-n}\rho\,\gamma^n
\]
is finite, with $\tau_L(X)=-ns_L$. The norm bound gives a second Lagrange multiplier $N$, carried by the set where $|A_L|_\gamma=L$, and we write $q=|N|_\gamma$ for its variation:
\begin{proposition}\label{prop:decomposition}
There exist positive currents $P,N$ of order zero such that, after modifying $A_L$ on a set of measure zero,
for every continuous section $\beta$ of $\Lr$,
\[
 Y=P-N,\qquad \beta\wedge P_{\ac}=\Tr_{A_L}\beta\,\tau_L,\qquad
 \beta\wedge N=\frac1L\langle A_L,\beta\rangle_\gamma\,q.
\]
In particular, $A_L$ is semipositive with $|A_L|_\gamma=L$ almost everywhere for $q$. Moreover, for every maximizing sequence $\omega_j$,
\begin{equation}\label{eqn:centre}
 \omega_j\wedge Y\longrightarrow n\,\tau_L-L\,q
\end{equation}
in total variation, and for every $\omega\in\Spos$,
\begin{equation}\label{eqn:pairing}
 \int_X\omega\wedge Y=n\,\tau_L(X)-L\,q(X).
\end{equation}
\end{proposition}
\begin{proof}
We write $A$ and $\tau$ for $A_L$ and $\tau_L$. We first determine the absolutely continuous parts. Let $y=Y_{\ac}/(\rho\,\gamma^n)$. On the absolutely continuous part of $\nu$, the function $g(x,b)$ is a positive multiple of $-m(b)/n-y(b)$. By Lemma~\ref{lemma:capped}, at almost every $x$ the form $A(x)$ therefore maximizes this last function on the positive definite part of $\overline{\mathcal U_x}$. At fixed $x$, the differential of $b\mapsto-m(b)/n$ at $A(x)$ is $m(A(x))\Tr_{A(x)}$. The outward unit normal at a boundary point is
\[\frac1L\langle A(x),\cdot\rangle_\gamma .\]
Hence the first order condition reads
\[
 y=m(A)\Tr_A-\frac{\kappa}{L}\,\langle A,\cdot\rangle_\gamma
\]
for a nonnegative coefficient $\kappa$ which vanishes where $|A|_\gamma<L$. Evaluating on $A$ gives $y(A)=n\,m(A)-L\kappa$, so $\kappa$ is measurable. We can therefore define a positive measure $q_{\ac}=\kappa\rho\,\gamma^n$, and
\[
 A\wedge Y_{\ac}=n\,\tau-L\,q_{\ac} .
\]
Since $A$ is bounded and $\tau$ is finite, so is $q_{\ac}$. Let $N_{\ac}$ and $P_{\ac}$ be the currents defined by
\[
 \beta\wedge N_{\ac}=\frac1L\langle A,\beta\rangle_\gamma\,q_{\ac},\qquad
 P_{\ac}=Y_{\ac}+N_{\ac},
\]
so that $N_{\ac}$ is positive and $\beta\wedge P_{\ac}=\Tr_A\beta\,\tau$. Since $|A|_\gamma=L$ almost everywhere for $q_{\ac}$, we have $q_{\ac}=|N_{\ac}|_\gamma$. The currents $P_{\ac}$ and $N_{\ac}$ need not be mutually singular.

For the singular part we use the spectral decomposition. The inner product $\langle\,,\rangle_\gamma$ identifies the density of $Y_{\sing}$ with respect to $|Y_{\sing}|_\gamma$ with a section $\theta$ of $\Lr$ of norm one. Write $\theta=\theta_+-\theta_-$, where $\theta_\pm$ are the positive and negative parts of $\theta$ relative to $\gamma$; they are semipositive and orthogonal. Let $P_{\sing},N_{\sing}$ be the positive currents defined by
\[
 \beta\wedge P_{\sing}=\langle\theta_+,\beta\rangle_\gamma\,|Y_{\sing}|_\gamma,\qquad
 \beta\wedge N_{\sing}=\langle\theta_-,\beta\rangle_\gamma\,|Y_{\sing}|_\gamma,
\]
and put
\[
 q_{\sing}=|\theta_-|_\gamma\,|Y_{\sing}|_\gamma ,
\]
which is the variation of $N_{\sing}$. The measure $|Y_{\sing}|_\gamma$ is carried by a set of volume zero. At the points of this set where $\theta_-$ is nonzero, we modify $A$ by setting
\[
 A=\frac{L\theta_-}{|\theta_-|_\gamma};
\]
this choice depends on $Y$, and gives
\[
 \beta\wedge N_{\sing}=\frac1L\langle A,\beta\rangle_\gamma\,q_{\sing} .
\]
With
\[
 P=P_{\ac}+P_{\sing},\qquad N=N_{\ac}+N_{\sing}
\]
we obtain the asserted decomposition, and $q=q_{\ac}+q_{\sing}$ since the two parts of $N$ are mutually singular.

We now compute the limit of the pairing along a maximizing sequence $\omega_j$. By Lemma~\ref{lemma:capped},
\[
 \omega_j\wedge Y_{\ac}\longrightarrow A\wedge Y_{\ac}=n\,\tau-Lq_{\ac}
\]
in total variation. On the other hand $\nu_{\sing}=|Y_{\sing}|_\gamma$, and $(\rho\,\gamma^n)/\nu$ vanishes $\nu_{\sing}$-almost everywhere. There $g(x,b)=-\langle\theta_+-\theta_-,b\rangle_\gamma$ is linear in $b$, and its supremum over $\mathcal U_x$ is $L|\theta_-|_\gamma$; indeed, $\langle\theta_+,b\rangle_\gamma$ is nonnegative and $\langle\theta_-,b\rangle_\gamma\le L|\theta_-|_\gamma$ by the Cauchy--Schwarz inequality; $b$ can be chosen arbitrarily close to $L\theta_-/|\theta_-|_\gamma$, or zero if $\theta_-$ vanishes. As $g_{\omega_j}$ tends to $g_{\mathcal U}$ in $L^1(\nu)$ (Lemma~\ref{lemma:capped}), we obtain
\[
 \omega_j\wedge Y_{\sing}=-g_{\omega_j}\,\nu_{\sing}
 \longrightarrow -g_{\mathcal U}\,\nu_{\sing}=-L\abs{\theta_-}_\gamma\nu_\sing=-Lq_{\sing}
\]
in total variation. Adding the two limits gives \eqref{eqn:centre}. Since the integral of $\omega\wedge Y$ is the same for every $\omega\in\Spos$, \eqref{eqn:pairing} follows.
\end{proof}

From now on, for each $\rho$ and $L$ we fix $Y$, $P$, $N$ and $q$ as in Proposition~\ref{prop:decomposition}, and $A_L$ denotes the representative chosen there. Determinants and inverses of $A_L$ only occur against measures absolutely continuous with respect to $\gamma^n$, where $A_L$ is positive definite, and the formula for $P_{\ac}$ reads
\[
 P_{\ac}=n\left(\frac{\rho\,\gamma^n}{A_L^n}\right)^{n+1}A_L^{n-1}.
\]

For positive Hermitian forms $b,b'$ at a point, we call \dfn{gap} the remainder in the first order Taylor expansion of $m/n$ at $b$, divided by $m(b)$:
\[
 e(b,b')=\Tr_b b'-n+\frac{m(b')-m(b)}{n\,m(b)};
\]
its leading term is given by
\begin{equation}\label{eqn:taylor}
 e(b,b+w)=\tfrac12|w|_b^2+\tfrac n2(\Tr_b w)^2+O(|w|_b^3).
\end{equation}
Put $\Phi(x)=x-\log x-1$ for real $x>0$. Then
\begin{equation}\label{eqn:gap}
 e(b,b')=\Tr\Phi(b^{-1}b')+\frac1n\Phi\left(\frac{m(b')}{m(b)}\right),
\end{equation}
 where the logarithms of the eigenvalues of $b^{-1}b'$ on the right-hand side cancel. In particular $e$ is nonnegative. Applying $(\sqrt x-1)^2\le\Phi(x)$ with $x=m(b')/m(b)$ gives
\begin{equation}\label{eqn:roots}
 \big|\sqrt{m(b')}-\sqrt{m(b)}\big|^2\le n\,m(b)\,e(b,b').
\end{equation}
The following bounds are uniform in $L$ and $\rho$:
\begin{corollary}\label{cor:comparison}
There is a constant $C$ such that, for every smooth positive $\rho$ and every $L\ge L_0(\rho)$,
\[
 \norm P+L\,q(X)\le C\tau_L(X),\qquad
 \tau_L(X)\le\int m(\omega_0)\,\rho\,\gamma^n .
\]
Furthermore, for every $\omega\in\Spos$ with $|\omega|_\gamma\le L$,
\begin{equation}\label{eqn:compare}
 \int\Tr_{A_L}\omega\,\tau_L\le n\,\tau_L(X),\quad
 \int e(A_L,\omega)\,\tau_L\le\frac1n\left(\int m(\omega)\,\rho\,\gamma^n-\tau_L(X)\right).
\end{equation}
\end{corollary}
\begin{proof}
We write $A$ and $\tau$ for $A_L$ and $\tau_L$. For $\beta=\omega\in\Spos$, the formulas for $\beta\wedge P_{\ac}$ and $\beta\wedge N$ in Proposition~\ref{prop:decomposition} turn \eqref{eqn:pairing} into
\[
 \int\Tr_A\omega\,\tau+\int\omega\wedge P_{\sing}
 +\int\frac{L^2-\langle A,\omega\rangle_\gamma}{L}\,q=n\,\tau(X) .
\]
The second term is nonnegative by positivity of $P_{\sing}$. If $|\omega|_\gamma\le L$, so is the third by the Cauchy--Schwarz inequality, since $|A|_\gamma=L$ almost everywhere for $q$. Dropping these two terms gives the first inequality in \eqref{eqn:compare}; the second follows from the definition of $e$, since $m(A)\,\rho\,\gamma^n=\tau$.

Now take $\omega=\omega_0$, and choose $c>0$ with $\omega_0\ge c\gamma$. The first two terms add up to $\int\omega_0\wedge P\ge c\norm P$. Since $|\omega_0|_\gamma\le L/2$, we have $\langle A,\omega_0\rangle_\gamma\le L^2/2$ almost everywhere for $q$. Hence
\[
 c\norm P+\frac L2\,q(X)\le n\tau(X).
\]
Finally, $\tau(X)=-ns_L$ is at most $-n\mathcal M_\rho(\omega_0)=\int m(\omega_0)\,\rho\,\gamma^n$, since $\omega_0\in\Spos_L$.
\end{proof}

\section{Regularity for fixed $L$}
\label{sec:translations}

For fixed $L$ we compare $A_L$ with its translates in a chart. A quadratic bound on the average change under translation, measured by pairing with the closed current $Y$ (Lemma~\ref{lemma:ball}) bounds the first derivatives of regularizations in $L^2$ uniformly as the radius tends to zero; thus $A_L$ belongs to $W^{1,2}$. The same bound eliminates the singular part of $P$ and gives the equation for $A_L$ on the set where $\Tr_\gamma A_L<L$ (Proposition~\ref{prop:interior}). Deriving Sobolev regularity from the almost optimality of translates is a known method in convex duality, which goes back to Brenier; see \cite{S}.

We work in a holomorphic chart, with coordinates $z_1,\dotsc,z_n$, so that translations commute with $\partial$ and $\db$. Let $\gamma_0$ be a flat metric on the chart,
\[
 \gamma_0=i\sum_k dz_k\wedge d\bar z_k,
\]
$\nabla^0$ the flat derivative and $\lambda$ Lebesgue measure; we write $\langle\,,\rangle_0$ and $|\cdot|_0$ for the inner products and norms induced by $\gamma_0$. The translations and averages below use this flat structure, whilst the norm in the bound $|A_L|_\gamma\le L$ is taken with $\gamma$. Denote by $\det\nolimits_{\gamma_0}$ the determinant relative to $\gamma_0$. Thus
\begin{gather*}
 A_L^n=(\det\nolimits_{\gamma_0}A_L)\gamma_0^n,
 \qquad \gamma_0^n=2^n n!\,\lambda,\\
 \tau_L=\zeta a_0^2\,\lambda,\qquad
 \zeta=\left(\frac{\rho\,\gamma^n}{\gamma_0^n}\right)^n
 \frac{\rho\,\gamma^n}{\lambda},\qquad
 a_0=(\det\nolimits_{\gamma_0}A_L)^{-n/2}.
\end{gather*}
The function $a_0$ depends on the chart; multiplying it by a smooth positive factor gives the global function
\[
 a_L=\sqrt{m(A_L)}=\left(\frac{\rho\,\gamma^n}{\gamma_0^n}\right)^{n/2}a_0,
\]
for which $\tau_L=a_L^2\,\rho\,\gamma^n$. For small $z\in\C^n$ let
\[
 B_z(x)=A_L(x+z),
\]
identifying the fibres by translation in the chart; thus $B_z(x)$ is a form at $x$, and 
\[
 \frac{m(B_z)}{m(A_L)}(x)=\Big(\frac{a_0(x+z)}{a_0(x)}\Big)^2 .
\]

Since $Y=P_{\ac}+P_{\sing}-N$, subtracting the limit $n\tau_L-Lq$ of \eqref{eqn:centre} from the pairing with the translate gives
\begin{equation}\label{eqn:three}
 B_z\wedge Y-(n\tau_L-Lq)
 =(\Tr_{A_L}B_z-n)\,\tau_L+B_z\wedge P_{\sing}
 +\frac{L^2-\langle A_L,B_z\rangle_\gamma}{L}\,q .
\end{equation}
We need a lower bound for each of the three terms on the right. The first term has no sign; by the definition of the gap $e$ it is
\[
 e(A_L,B_z)\,\tau_L-\frac1n\big(m(B_z)-m(A_L)\big)\,\rho\,\gamma^n ,
\]
where the gap is nonnegative. The second term is nonnegative. In the third, $|A_L|_\gamma=L$ almost everywhere for $q$, so
\[
 2\big(L^2-\langle A_L,B_z\rangle_\gamma\big)=|B_z-A_L|_\gamma^2+L^2-|B_z|_\gamma^2 .
\]
The difference $L^2-|B_z|_\gamma^2$ is bounded below by the sum of a term linear in $z$, whose average over a ball centred at zero vanishes, and a remainder bounded in absolute value by
\[
 \tfrac12|B_z-A_L|_\gamma^2+CL^2|z|^2 .
\]
Denote by $\mathbb B_r(x)$ the Euclidean ball of radius $r$ centred at $x$ and by $\eta_r$ the uniform probability measure on $\mathbb B_r(0)$. For a bounded nonnegative Borel function $f$ with compact support in the chart put
\[
 \begin{aligned}
 \mathcal{F}_f(z)&=\int f\,e(A_L,B_z)\,\tau_L+\int f\,B_z\wedge P_{\sing}
       +\int f\,\frac{|B_z-A_L|_\gamma^2}{4L}\,q,\\
 \loss_f(r)&=\int \mathcal{F}_f\,\eta_r .
 \end{aligned}
\]
We call the ball average $\loss_f(r)$ of $\mathcal{F}_f$ the \dfn{loss} at radius $r$. The form $A_L$ fixed in Proposition~\ref{prop:decomposition} is used here to integrate against $q$, whilst the average of $B_z$ is not affected by the choice, due to Fubini's theorem.

To use the pluriclosed equation and the closedness of $Y$, we express the difference between the mean over a ball and the centre through the Laplacian $\Delta_0$ of the flat derivative $\nabla^0$. Let
\[
 \Delta_0=\sum_k\partial_k\partial_{\bar k},\qquad
 Q_r f=\frac{n+1}{r^2}(\eta_r*f-f)
\]
for a locally integrable function $f$; these operators act on forms coefficient by coefficient. Suppose that $k_r$ is an integrable function with compact support such that
\[
 \Delta_0 k_r=\frac{n+1}{r^2}(\eta_r-\delta_0)
\]
in distributions. Then every locally integrable $f$ satisfies
\begin{equation}\label{eqn:ballformula}
 Q_rf=\Delta_0(k_r*f)
\end{equation}
in distributions. Convolution with $k_r$ commutes with $\partial$ and $\db$, so it preserves the pluriclosed equation. We take
\[
 k_r=\frac{n+1}{r^2}(\Gamma*\eta_r-\Gamma),
\]
where $\Gamma$ is the fundamental solution of $\Delta_0$ on $\C^n$, that is, the negative multiple of $|z|^{2-2n}$ with $\Delta_0\Gamma=\delta_0$.
\begin{lemma}\label{lemma:newton}
The function $k_r$ satisfies
\[
 \Delta_0k_r=\frac{n+1}{r^2}(\eta_r-\delta_0)
\]
in distributions. It is nonnegative, vanishes outside $\mathbb B_r(0)$, belongs to $W^{1,1}$ and has integral one against $\lambda$; both $k_r$ and $|dk_r|_0$ are radial and radially decreasing, and $k_r(z)=r^{-2n}k_1(z/r)$.
\end{lemma}
\begin{proof}
The equation holds by the definition of $\Gamma$, and the scaling because $\Gamma$ is homogeneous of degree $2-2n$. Since $\Gamma$ is subharmonic, the submean inequality gives $k_r\ge0$.  Since $\eta_r$ is rotationally symmetric, for every $x\ne0$
\[
 (\Gamma*\eta_r)(x)=\Gamma(x)\,\eta_r\big(\mathbb B_{|x|}(0)\big)
 +\int_{\{|y|>|x|\}}\Gamma(y)\,\eta_r
\]
(\cite[Theorem~9.7, proof, (5)]{LL}); the sphere $\{|y|=|x|\}$ has measure zero for $\eta_r$. In particular $\Gamma*\eta_r=\Gamma$ outside $\mathbb B_r(0)$, which is part (3) of the same theorem, so $k_r$ vanishes there. Inside the ball, $k_r$ is smooth away from the origin, where $\Gamma$ is singular. Write $\Gamma(s)$ and $k_r(s)$ for the values at radius $s$. For $0<s<r$ we have $\eta_r(\mathbb B_s(0))=(s/r)^{2n}$; in the derivative of the right-hand side along the radius, the two terms containing the derivative of this function cancel, and
\[
 -k_r'(s)=\frac{n+1}{r^2}\Gamma'(s)\bigl(1-(s/r)^{2n}\bigr),
 \qquad\Gamma'(s)=C_n s^{1-2n},\qquad 0<s<r,
\]
with a constant $C_n>0$ depending only on the dimension. Hence both $k_r$ and $|dk_r|_0$ are radially decreasing. Near the origin they are bounded by multiples of $|z|^{2-2n}$ and $|z|^{1-2n}$, which are integrable, so $k_r$ belongs to $W^{1,1}$. Taking $f=|z|^2$ in \eqref{eqn:ballformula}, for which both $Q_rf$ and $\Delta_0 f$ equal $n$, shows that the integral of $k_r$ against $\lambda$ is one.
\end{proof}

We put
\[
 U_r=k_r*A_L,\qquad u_r=k_r*a_0 .
\]
The following operators use the flat metric, normalized as follows. The coframe $\{dz_1,\dotsc,dz_n\}$ is unitary for $\gamma_0$ and the exterior monomials in the $dz_k,d\bar z_k$ are orthonormal. The adjoint $\Lambda_0$ of the wedge product with $\gamma_0$ and the adjoints $\partial_0^*$, $\db_0^*$ of $\partial$, $\db$ are then
\[
 \Lambda_0=-i\sum_k\partial_{\bar z_k}\hook\partial_{z_k}\hook\,,\qquad
 \partial_0^*=-\sum_k\partial_{z_k}\hook\nabla^0_{\partial_{\bar z_k}},\qquad
 \db_0^*=-\sum_k\partial_{\bar z_k}\hook\nabla^0_{\partial_{z_k}},
\]
so that $\Lambda_0\gamma_0=n$, and $\Lambda_0$ is the trace $\Tr_{\gamma_0}$ on $(1,1)$-forms. For a real $(1,1)$-form $U=i\sum U_{j\bar k}\,dz_j\wedge d\bar z_k$, the formula for $\db_0^*$ gives
\[
 -i\db_0^*U=\sum_{j,k}\partial_kU_{j\bar k}\,dz_j .
\]
The Kähler identities for $\gamma_0$ read
\[
 [\Lambda_0,\db]=-i\partial_0^*,\qquad
 [\Lambda_0,\partial]=i\db_0^*,\qquad
 \db\db_0^*+\db_0^*\db=-\Delta_0 .
\]
By these identities, every smooth real $(1,1)$-form $U$ satisfies
\begin{equation}\label{eqn:contracted}
 \Delta_0 U=i\Lambda_0\partial\db U
 +\re\bigl(i\db(\partial\Tr_{\gamma_0}U+2i\db_0^*U)\bigr).
\end{equation}

For $(1,0)$-forms $\alpha,\alpha'$ and a positive current $P$ of order zero, the measure $i\alpha\wedge\bar\alpha'\wedge P$ is the Hermitian pairing supplied by $P$; for a bounded nonnegative Borel function $f$ we write
\[
 \norm{\alpha}_{L^2(fP)}^2=\int f\,i\alpha\wedge\bar\alpha\wedge P ,
\]
whilst $L^2(fq)$ and $L^2(f\tau_L)$ are the usual spaces for the scalar measures $fq$ and $f\tau_L$, with the flat norm on forms and tensors.
\begin{lemma}\label{lemma:translation}
Let $f$ be a bounded nonnegative Borel function with compact support in a chart. Let $\rho$ be smooth and take $L\ge L_0(\rho)$. For sufficiently small $r>0$, depending only on the support of $f$, there is a constant $C$ depending only on the chart and $\gamma$ such that
\begin{equation}\label{eqn:superlevel}
 \int(k_r+r|dk_r|_0)\mathcal{F}_f\,\lambda
 \le C\sup_{0<s\le r}\loss_f(s)
\end{equation}
and
\begin{multline}\label{eqn:kernel}
 \norm{\db_0^*U_r}_{L^2(fP)}^2+\norm{\nabla^0 U_r}_{L^2(fq)}^2
 +\frac1{r^2}\norm{U_r-A_L}_{L^2(fq)}^2\\
 {}+\frac1L\norm{\nabla^0 U_r}_{L^2(f\tau_L)}^2
 +L\int f\zeta|du_r|_0^2\,\lambda
 \le\frac{CL}{r^2}\sup_{0<s\le r}\loss_f(s).
\end{multline}
\end{lemma}
\begin{proof}
We write $A$ and $\tau$ for $A_L$ and $\tau_L$. Since $A$ is bounded and $k_r\in W^{1,1}$, the form $U_r$ is $C^1$ where the closed ball of radius $r$ stays in the chart, with
\[
 \nabla^0 U_r=dk_r*A .
\]

By Lemma~\ref{lemma:newton}, the integrals of the nonnegative radially decreasing functions $k_r$ and $r|dk_r|_0$ are one and a constant independent of $r$. Writing each as the integral of the characteristic functions of its superlevel sets expresses it as a weighted average of normalized characteristic functions of balls of radius at most $r$, with total weight equal to its integral. This gives \eqref{eqn:superlevel}.

The proof of \eqref{eqn:kernel} is based on two bounds for increments. In the fixed chart frame,
\begin{equation}\label{eqn:derivativeformula}  
 \nabla^0 U_r(x)=-\int dk_r(z)\otimes(B_z(x)-A(x))\,\lambda,
\end{equation}
where we have used that $dk_r$ is odd. In each derivative estimate we apply Cauchy--Schwarz against $|dk_r|_0\,\lambda$, taking the direction of $dk_r$ into the integrand. The squared norm of the integral is at most the integral of the squared norm against this measure times $
 \norm{dk_r}_{L^1(\lambda)}\le C/r$.  
For $\db_0^*U_r$ the coordinate formula above contracts the second index with the vector of holomorphic derivatives of $k_r$, whose flat norm is at most $|dk_r|_0$.

We first estimate $\db_0^*U_r$ against $fP_{\ac}$. The contraction leaves one index of the increment to be measured with $A(x)$, since
\[i\alpha\wedge\bar\alpha\wedge P_{\ac}=|\alpha|_A^2\,\tau .\]
Where $A(x)$ is positive definite, we use the following norm of a Hermitian form $H$ at $x$:
\[
 |H|_{A,\gamma_0}^2=\sum_{j,k}|H(e_j,f_k)|^2,
\]
where $\{e_j\}$ is $A(x)$-orthonormal and $\{f_k\}$ is $\gamma_0(x)$-orthonormal. Contracting the second index with a flat unit vector gives a form of squared $A$-norm at most this sum. Write $G$ for the matrix of $\gamma_0(x)$ in the frame $\{e_j\}$.  With $H=B_z(x)-A(x)$, the bounds at $x$ and $x+z$ and comparability of $\gamma$ with the flat metric give
\[
 I+B_z(x)\le CLG,\qquad G^{-1}\le CL(I+B_z(x))^{-1}.
\]
The second index in the norm contracts with $G^{-1}$. Hence, denoting by $\lambda_j$ the eigenvalues of $B_z(x)$ relative to $A(x)$,
\[
 |H|_{A,\gamma_0}^2=\Tr(G^{-1}H^2)
 \le CL\sum_j\frac{(\lambda_j-1)^2}{1+\lambda_j}
 \le CL\,e(A,B_z).
\]
Indeed, each summand is at most $2(\sqrt{\lambda_j}-1)^2$, hence at most $2\Phi(\lambda_j)$, and we apply \eqref{eqn:gap}. Thus Cauchy--Schwarz gives
\[
 \norm{\db_0^*U_r}_{L^2(fP_{\ac})}^2
 \le\frac{CL}r\int |dk_r(z)|_0\left(\int f\,e(A,B_z)\,\tau\right)\lambda .
\]
In estimating the integral against \(P_{\sing}\), we use \eqref{eqn:derivativeformula} without subtracting $A(x)$. In the fixed flat frame the contraction with a unit direction gives a $(1,0)$-form $\alpha$ with
\[
 i\alpha\wedge\bar\alpha\le B_z^2\le CLB_z ,
\]
where the square is relative to $\gamma_0$; indeed, the first inequality follows by bounding the projection onto that direction by the identity. Pairing with the positive current $P_{\sing}$ gives
\[
 \norm{\db_0^*U_r}_{L^2(fP_{\sing})}^2
 \le\frac{CL}r\int |dk_r(z)|_0\left(\int f\,B_z\wedge P_{\sing}\right)\lambda .
\]
Adding gives
\[\norm{\db_0^*U_r}_{L^2(fP)}^2\le\frac{CL}r\int |dk_r|_0\mathcal{F}_f\,\lambda .\]

For $\nabla^0 U_r$ against $fq$ the flat norm and the norm relative to $\gamma$ are comparable. The last term of $\mathcal{F}_f$ therefore gives
\[
 \norm{\nabla^0 U_r}_{L^2(fq)}^2
 \le\frac Cr\int |dk_r(z)|_0\left(\int f|B_z-A|_\gamma^2\,q\right)\lambda
 \le\frac{CL}r\int |dk_r|_0\mathcal{F}_f\,\lambda .
\]

For the third term, since $k_r$ is a probability density,
\[
 U_r(x)-A(x)=\int k_r(z)(B_z(x)-A(x))\,\lambda .
\]
Jensen's inequality and the same term of $\mathcal{F}_f$ give
\[
 \frac1{r^2}\norm{U_r-A}_{L^2(fq)}^2
 \le\frac{CL}{r^2}\int k_r \mathcal{F}_f\,\lambda .
\]

For $\nabla^0 U_r$ against $f\tau$ we use the gap again. Since $A\le CL\gamma_0$, replacing the $A$ entry by $\gamma_0$ costs a factor $CL$ in squared norm. Thus
\[
 |B_z-A|_0^2\le CL|B_z-A|_{A,\gamma_0}^2\le CL^2 e(A,B_z),
\]
so that
\[
 \frac1L\norm{\nabla^0 U_r}_{L^2(f\tau)}^2
 \le\frac{CL^2}{Lr}\int |dk_r|_0 \mathcal{F}_f\,\lambda
 =\frac{CL}r\int |dk_r|_0 \mathcal{F}_f\,\lambda .
\]

Finally, $a_0$ is locally square integrable since $\tau=\zeta a_0^2\,\lambda$. We have $du_r=dk_r*a_0$ weakly and we proceed as before, eliminating $a_0(x)$ by using that $dk_r$ is odd. The second increment bound follows from \eqref{eqn:roots} multiplied by $\rho\,\gamma^n$, since the square roots of $m(B_z)$ and $m(A)$ have the same factor at $x$:
\[
 \zeta(x)|a_0(x+z)-a_0(x)|^2\,\lambda\le n\,e(A,B_z)\,\tau .
\]
Thus the first term of $\mathcal{F}_f$ gives
\[
 L\int f\zeta|du_r|_0^2\,\lambda
 \le\frac{CL}r\int |dk_r|_0\mathcal{F}_f\,\lambda .
\]
Summing and applying \eqref{eqn:superlevel} gives \eqref{eqn:kernel}.
\end{proof}

The test inequality below is the integrated form of \eqref{eqn:three}.  For a compact subset $K$ of a chart we write $\mathcal{F}_K$ and $\loss_K$ for $\mathcal{F}_{\one_K}$ and $\loss_{\one_K}$, where $\one_K$ is the characteristic function of $K$.
\begin{lemma}\label{lemma:ball}
In each chart of the atlas there is a constant $C$, depending only on the chart and $\gamma$, such that, for every smooth positive $\rho$, every $L\ge L_0(\rho)$ and every nonnegative $C^1$ function $f$ with compact support in the chart,
\begin{equation}\label{eqn:test}
 \frac{n+1}{r^2}\loss_f(r)-\frac1n\int f\zeta\, Q_r(a_0^2)\,\lambda
 \le\re\int i(\partial\Tr_{\gamma_0}U_r+2i\db_0^*U_r)\wedge\db f\wedge Y
 +CL\int f\,q
\end{equation}
for every sufficiently small $r$, depending only on the support of $f$. Furthermore, for each compact subset $K$ of the chart there is a constant $C_K$, independent of $\rho$ and $L$, such that for every smooth positive $\rho$ and every $L\ge L_0(\rho)$
\begin{equation}\label{eqn:quadratic}
 \loss_K(r)\le C_K L\tau_L(X)\,r^2
\end{equation}
for all $0<r\le r_0$. The threshold $r_0>0$ may depend on $K$ and $\rho$, but not on $L$.
\end{lemma}
\begin{proof}
We write $A$ and $\tau$ for $A_L$ and $\tau_L$. To obtain the test inequality, let $\omega_j$ be a maximizing sequence. Since $k_r*\omega_j$ is pluriclosed, pairing \eqref{eqn:contracted} for $U=k_r*\omega_j$ with $fY$ and applying Stokes' theorem to the closed current $Y$ gives
\[
 \int f\,\Delta_0(k_r*\omega_j)\wedge Y
 =\re\int i\big(\partial\Tr_{\gamma_0}(k_r*\omega_j)
 +2i\db_0^*(k_r*\omega_j)\big)\wedge\db f\wedge Y .
\]
Only first derivatives occur on the right. At fixed $r$, $k_r*\omega_j\to U_r$ in $C^1$ locally, as one sees by approximating $k_r$ and its derivatives in $L^1$ by bounded kernels and using the uniform bound and $L^1$ convergence of $\omega_j$. Thus the right-hand side tends to the first integral on the right of \eqref{eqn:test}.

On the left, \eqref{eqn:ballformula} gives
\[
 \frac{r^2}{n+1}\Delta_0(k_r*\omega_j)=\eta_r*\omega_j-\omega_j .
\]
At fixed $r$ the density of $\eta_r$ is bounded, so local $L^1$ convergence gives uniform convergence of the first term to $\eta_r*A$ on the support of $f$. Pairing with $fY$ and applying Fubini's theorem gives the average of the pairings with $B_z$, since $A$ is bounded and $Y$ has finite variation on the compact neighbourhood used for translation. For the unaveraged term, \eqref{eqn:centre} gives convergence of $\omega_j\wedge Y$ to $n\tau-Lq$ in total variation. Combining the two limits gives
\[
 \lim_{j\to\infty}\int f\,\Delta_0(k_r*\omega_j)\wedge Y
 =\frac{n+1}{r^2}\int\left(\int f\,[B_z\wedge Y-(n\tau-Lq)]\right)\eta_r .
\]
We apply \eqref{eqn:three} to the measure in the inner integral. By the definition of $e$,
\[
 (\Tr_A B_z-n)\,\tau=e(A,B_z)\,\tau
 -\frac{\zeta(x)}n\big(a_0(x+z)^2-a_0(x)^2\big)\,\lambda ,
\]
and the average of the last term multiplied by $f$ is $-\frac{r^2}{n(n+1)}f\zeta\,Q_r(a_0^2)\lambda$. Since $|A|_\gamma=L$ almost everywhere for $q$, we estimate the term against $q$ using
\[
 2(L^2-\langle A,B_z\rangle_{\gamma(x)})=|B_z-A|_{\gamma(x)}^2+L^2-|B_z|_{\gamma(x)}^2 .
\]
We bound $L^2$ below by the square of the norm of $A(x+z)$ relative to $\gamma(x+z)$, and expand the metric at $x$. Replacing $B_z$ by $A$ in the term linear in $z$ costs $CL|z||B_z-A|_{\gamma(x)}$, absorbed by half the square and $CL^2|z|^2$. The remaining linear term averages to zero, giving \eqref{eqn:test}.

To bound the loss on $K$, take $f=\psi^2$ in \eqref{eqn:test} and in Lemma~\ref{lemma:translation}, for a smooth bump $\psi$ equal to one near $K$. By symmetry and \eqref{eqn:ballformula},
\[
 \int f\zeta\, Q_r(a_0^2)\,\lambda=\int a_0^2 Q_r(f\zeta)\,\lambda
 =\int a_0^2\big(k_r*\Delta_0(f\zeta)\big)\,\lambda .
\]
On a fixed compact neighbourhood of the support, $|\Delta_0(f\zeta)|\le C_K L\zeta$: indeed, $\log\zeta-(n+1)\log\rho$ is independent of $\rho$ and $L$ and the flat and Chern connections differ by a bounded tensor, so the bound follows from $L\ge L_0(\rho)$. Since $k_r*\Delta_0(f\zeta)\to\Delta_0(f\zeta)$ uniformly, for small $r$ the error is at most the minimum of $\zeta$ there. This is the only condition on $r$ involving $\rho$, and it does not involve $L$. Thus the scalar term costs at most $C_K L\tau(X)$.

On the right of \eqref{eqn:test}, closedness of $Y$ gives
\[
 \re\int i\,\partial\Tr_{\gamma_0}U_r\wedge\db f\wedge Y
 =-\int\Tr_{\gamma_0}U_r\,i\partial\db f\wedge Y ,
\]
which is at most $C_K L\tau(X)$, since $\norm P+L\,q(X)\le C\tau(X)$ by Corollary~\ref{cor:comparison} and $|\Tr_{\gamma_0}U_r|\le CL$. The last term in \eqref{eqn:test} costs $C_K\tau(X)$. Since $|\partial f|_0\le C_K\sqrt f$ and $|N|_\gamma=q$, the term with $\db_0^*U_r$ costs at most
\begin{multline*}
 C_K\big(\norm P^{1/2}\norm{\db_0^*U_r}_{L^2(fP)}
 +q(X)^{1/2}\norm{\nabla^0 U_r}_{L^2(fq)}\big)\\
 \le\frac{C_K}r\left(L\tau(X)\sup_{0<s\le r}\loss_f(s)\right)^{1/2}
\end{multline*}
by \eqref{eqn:kernel} and the same bound of Corollary~\ref{cor:comparison}. Thus Young's inequality gives
\[
 \loss_f(r)\le C_K r^2L\tau(X)+\tfrac12\sup_{0<s\le r}\loss_f(s).
\]
The supremum is finite, since $\norm P$ and $q(X)$ are finite, $|A|_\gamma\le L$, $\zeta$ is locally bounded above and away from zero and $a_0^2$ is locally integrable. Taking the supremum over smaller radii and absorbing gives \eqref{eqn:quadratic}, since $\loss_K\le\loss_f$.
\end{proof}

The set where $\Tr_\gamma A_L<L$ need not be open. We compute derivatives there after composing with smooth cutoffs supported in compact subsets of the positive definite cone, using that Sobolev functions have the same derivative almost everywhere where they agree. Since $|b|_\gamma\le\Tr_\gamma b$ for semipositive $b$, this set lies in $\{|A_L|_\gamma<L\}$, and the margin in the trace is what the proof uses.
\begin{proposition}\label{prop:interior}
The singular part $P_{\sing}$ vanishes, $A_L$ and $a_L$ belong to $W^{1,2}(X)$ and, almost everywhere on the set $\{\Tr_\gamma A_L<L\}$,
\[
 \partial\left[\left(\frac{\rho\,\gamma^n}{A_L^n}\right)^{n+1}A_L^{n-1}\right]=0 .
\]
\end{proposition}
\begin{proof}
We write $A$ and $\tau$ for $A_L$ and $\tau_L$, and $\det$ for $\det\nolimits_{\gamma_0}$. Fix a compact subset $K$ of a chart. The smallest eigenvalue of $B_z$ relative to $\gamma_0$ is at least $(CL)^{1-n}\det A(x+z)$, so positivity of $P_{\sing}$ and \eqref{eqn:quadratic} give
\[
 \int_K\left(\int\det A(x+z)\,\eta_r\right)\gamma_0\wedge P_{\sing}
 \le (CL)^{n-1}\loss_K(r)\le C_{K,L,\rho}\,r^2 .
\]
On the other hand, applying Jensen's inequality for the convex function $y\mapsto y^{-1/n}$ to $a_0(x+z)^2$ with respect to the ball probability measure $\eta_r$ gives
\[
 \frac1{r^2}\int\det A(x+z)\,\eta_r
 \ge\left(\frac{\lambda(\mathbb B_1(0))}{\int_{\mathbb B_r(x)}a_0^2\,\lambda}\right)^{1/n}
 \longrightarrow+\infty
\]
uniformly on $K$. Indeed, $\lambda(\mathbb B_r(x))=r^{2n}\lambda(\mathbb B_1(0))$, so the factor $r^2$ from Jensen's inequality cancels $1/r^2$. Since this volume does not depend on $x$ and tends to zero with $r$, absolute continuity of the integral of $a_0^2$ on a compact neighbourhood of $K$ shows that the denominator tends to zero uniformly for $x\in K$. Thus the flat trace measure $\gamma_0\wedge P_{\sing}$ vanishes on $K$, and so does $P_{\sing}$ by positivity.

In \eqref{eqn:kernel} with $f=\one_K$, the measures on $K$ for $\nabla^0 U_r$ and $du_r$ are $\tau=\zeta a_0^2\,\lambda$ and $\zeta\,\lambda$, respectively. At fixed $L,\rho$ both densities are bounded away from zero on $K$: the norm bound gives an upper bound for $\det A$, hence a positive lower bound for $a_0$, and $\zeta$ is smooth and positive. Thus the quadratic bound \eqref{eqn:quadratic} gives uniform bounds for $\nabla^0 U_r$ and $du_r$ in $L^2(K,\lambda)$. Since the convolutions converge in $L^2_{\rm loc}$, weak compactness gives $A,a_0\in W^{1,2}_{\rm loc}$. This gives the assertion for $a_L$, a smooth multiple of $a_0$ in each chart.

For the last part, note that if $A$ were smooth with $|A|_\gamma<L$ everywhere, then $q$ and $N$ would vanish, so that $Y=P_{\ac}$, and the equation would be the closedness of $Y$, read through the formula for $P_{\ac}$ which follows Proposition~\ref{prop:decomposition}. In general $A$ is only in $W^{1,2}$, the set $\{\Tr_\gamma A<L\}$ need not be open, and $N$ can be carried by points arbitrarily close to it. We therefore compare $Y$ with a weakly differentiable form $\Psi$, obtained from $P_{\ac}$ by cutting it off where $A$ degenerates, and control the error $Y-\Psi$ by the loss.

Let $\eps_0>0$ and put
\[
 K_{\eps_0}=\{x\in K\mid A(x)\ge\eps_0\gamma_0,\
 \Tr_{\gamma(x)}A(x)\le L-\eps_0\}.
\]
We multiply the $(n-1,n-1)$-form $P_{\ac}$ by a smooth cutoff in $A$ with values in $[0,1]$, zero near rank loss and one where
\[
 A\ge\frac{\eps_0}{4n}\,\gamma_0 .
\]

The resulting form $\Psi$ has coefficients in $W^{1,2}_{\rm loc}$. Since $Y$ is closed, differentiating $k_r*(Y-\Psi)$ by $\partial$ gives $-\partial(k_r*\Psi)$. We evaluate this convolution at the displaced point $x+z\in K_{\eps_0}$, whilst the error measure is at the base point $x$.

Since $\gamma$ is smooth on a compact neighbourhood $K'$ of $K$, there is $c_K>0$ such that, for $x\in K'$ and $|z|\le c_K\eps_0/L$, the norms relative to $\gamma(x)$ and $\gamma(x+z)$ of a form of norm at most $L$ differ by at most $\eps_0/2$. We claim that for such $z$ we have, as measures in $x$ on the set of the $x\in K'$ with $x+z\in K_{\eps_0}$,
\[
 |Y-\Psi|_{\gamma}\le C_{\eps_0,L,K}\left(
 e(A(x),A(x+z))\,\tau
 +\frac{|A(x+z)-A(x)|_{\gamma(x)}^2}{4L}\,q\right).
\]
Indeed, $Y-\Psi$ is the difference of $P_{\ac}-\Psi$ and $N$, since $P_{\sing}$ vanishes, and $|N|_\gamma=q$. For $q$-almost every $x$ the norm of $A(x)$ relative to $\gamma(x)$ is $L$, whilst
\[
 |A(x+z)|_{\gamma(x+z)}\le\Tr_{\gamma(x+z)}A(x+z)\le L-\eps_0;
\]
thus the choice of $c_K$ gives $|A(x+z)-A(x)|_{\gamma(x)}\ge\eps_0/2$. The positive current $P_{\ac}-\Psi$ has variation bounded by $\Tr_A\gamma\,\tau\le C\Tr_A\gamma_0\,\tau$ and is carried by the set where the smallest eigenvalue of $A(x)$ relative to $\gamma_0$ is less than the threshold. There the definition of $e$ and $A(x+z)\ge\eps_0\gamma_0$ give
\[
 \Tr_{A(x)}\gamma_0>\frac{4n}{\eps_0},\qquad
 e(A(x),A(x+z))\ge\eps_0\Tr_{A(x)}\gamma_0-n-\frac1n
 \ge\frac{\eps_0}2\Tr_{A(x)}\gamma_0 .
\]

Since $k_r\in W^{1,1}$, its convolution with a locally finite measure has locally integrable first derivatives given by convolution with $dk_r$, as one sees by testing against smooth forms and applying Fubini's theorem. At the point $x+z$, the measure at $x$ enters this convolution with the weight $dk_r(z)$. Since $k_r$ is supported in the ball of radius $r$, for $r\le c_K\eps_0/L$ so small that $K'$ contains the points at distance at most $r$ from $K$, the claim and the bound \eqref{eqn:superlevel} of Lemma~\ref{lemma:translation} give
\[
 \norm{\nabla^0[k_r*(Y-\Psi)]}_{L^1(K_{\eps_0},\lambda)}
 \le C_{\eps_0,L,K}\int|dk_r|_0\mathcal{F}_{K'}\,\lambda
 \le C_{\eps_0,L,\rho,K}\,r
\]
by \eqref{eqn:quadratic}. Now $\partial(k_r*Y)$ vanishes and $\partial(k_r*\Psi)$ converges to $\partial\Psi$ in $L^2_{\rm loc}$. Thus $\partial\Psi$ vanishes almost everywhere on $K_{\eps_0}$, where $\Psi$ agrees with $P_{\ac}$. Letting $\eps_0$ decrease to zero and exhausting the charts gives the equation, by the formula for $P_{\ac}$.
\end{proof}

\section{Estimates uniform in $L$}
\label{sec:reciprocal}
We wish to cut off $A_L$ at large values of its trace, uniformly in $L$. We write $I_L$ for the energy associated with the pair $(L,\rho)$, suppressing the second index:
\[
 t=\Tr_\gamma A_L,\qquad
 I_L=\int_X|\partial\log\rho|_\gamma^2\,\tau_L .
\]
The bounds of Lemma~\ref{lemma:ball} grow like $L$: the test inequality \eqref{eqn:test} contains $CL\int f\,q$, and the quadratic bound \eqref{eqn:quadratic} has a factor $L$. We divide the test function in \eqref{eqn:test} by a smoothed trace. At fixed $\rho$ we bound the integral of $|\partial\log t|_{A_L}^2$ against $\tau_L$ on each level set $\{R<t<2R\}$ with $R\ge1$, to control the derivative of the cutoff in Section~\ref{sec:volume}. At $R=1$ the same test bounds the derivatives of $A_L$ on sets of bounded trace, as needed to pass to the limit on these sets in Section~\ref{sec:density}.

For the flat estimates take any finite partition of unity by squares $\varphi=\psi^2$ of smooth real functions supported in holomorphic charts, so that $|\partial\varphi|_0\le C\sqrt\varphi$. In each chart we fix a flat metric $\gamma_0$. The constants $C$ of this section also depend on the partition and on these metrics. For $R\ge1$ put in each chart
\[
 t_0=\Tr_{\gamma_0}A_L,\qquad t_R=R+t_0 .
\]
To see which quadratic form arises, write $A$ and $\tau$ for $A_L$ and $\tau_L$ and suppose first that $A$ is smooth, positive definite and pluriclosed, and that $Y=P$ is closed and absolutely continuous; thus $N$ and $q$ vanish, and $\beta\wedge Y=\Tr_A\beta\,\tau$ for every $(1,1)$-form $\beta$. Fix a chart of the partition, and let $f$ be a real smooth function with compact support in the chart. We compute the integral of $f\,\Tr_A(\Delta_0 A)$ against $\tau$ in two ways.

For the first computation, identify $A$ with its coefficient matrix and put
\[
 \ell=\log\det\nolimits_{\gamma_0}A=-\frac2n\log a_0 .
\]
Since $\gamma_0$ has constant coefficients,
\[
 \partial_k\ell=\Tr(A^{-1}\partial_kA),\qquad
 \partial_{\bar k}A^{-1}=-A^{-1}(\partial_{\bar k}A)A^{-1},
\]
so that
\[
 \Delta_0\ell=\Tr_A(\Delta_0 A)
 -\sum_k\Tr\big(A^{-1}(\partial_{\bar k}A)A^{-1}(\partial_kA)\big).
\]
Since $A$ is Hermitian, $\partial_{\bar k}A$ is the adjoint of $\partial_kA$. Hence the sum is the square of the norm of $(\nabla^0)^{1,0}A$ in which the index of the derivative is measured with $\gamma_0$ and the other two with $A$; denote it by $E_0$. We now integrate against $f\tau$. Since $\tau=\zeta e^{-n\ell}\lambda$, integrating by parts gives
\begin{align*}
 \int f\,\Delta_0\ell\,\tau
 &=-\re\int\langle\partial\ell,\partial(f\zeta e^{-n\ell})\rangle_0\,\lambda\\
 &=n\int f|\partial\ell|_0^2\,\tau
 -\re\int\langle\partial\ell,\partial f+f\,\partial\log\zeta\rangle_0\,\tau ,
\end{align*}
where the term with $n$ comes from differentiating the density. Therefore
\[
 \int f\,\Tr_A(\Delta_0 A)\,\tau
 =\int f(E_0+n|\partial\ell|_0^2)\,\tau
 -\re\int\langle\partial\ell,\partial f+f\,\partial\log\zeta\rangle_0\,\tau .
\]
For the second computation, we apply \eqref{eqn:contracted} to $U=A$; since $A$ is pluriclosed, the first term vanishes. Pairing with $fY$ and applying Stokes' theorem to the closed current $Y$, we obtain
\begin{align*}
 \int f\,\Tr_A(\Delta_0 A)\,\tau&=\int f\,\Delta_0 A\wedge Y
 =\re\int i(\partial t_0+2i\db_0^*A)\wedge\db f\wedge Y\\
 &=\re\int\langle\partial t_0+2i\db_0^*A,\partial f\rangle_A\,\tau .
\end{align*}
In the resulting identity between the two computations, the factor $\partial t_0+2i\db_0^*A$ on the right has the size of the trace times a logarithmic derivative, which is not bounded independently of $L$. We therefore divide the test function by the trace: take
\[
 f=\frac{\varphi}{t_R},\qquad s=\partial\log t_R,\qquad
 \iota=\frac{-i\db_0^*A}{t_R}.
\]
Then
\[
 \partial t_0+2i\db_0^*A=t_R(s-2\iota),\qquad
 \partial f=\frac{\partial\varphi-\varphi s}{t_R},
\]
the factors $t_R$ cancel in the pairing, and the identity becomes
\begin{equation}\label{eqn:reciprocal}
 \int f(E_0+n|\partial\ell|_0^2)\,\tau
 -\re\int\langle\partial\ell,\partial f+f\,\partial\log\zeta\rangle_0\,\tau=\re\int\langle s-2\iota,\partial\varphi-\varphi s\rangle_A\,\tau .
\end{equation}
Collecting on the left the terms quadratic in the derivatives of $A$, we obtain $\varphi$ times
\[
 \upsilon=\frac{E_0+n|\partial\ell|_0^2+\re\langle\partial\ell,s\rangle_0}{t_R}
 +|s|_A^2-2\re\langle\iota,s\rangle_A .
\]
Thus
\begin{equation}\label{eqn:collected}
 \int\varphi\upsilon\,\tau
 =\re\int\left(\langle s-2\iota,\partial\varphi\rangle_A
 +\frac{\langle\partial\ell,
 \partial\varphi+\varphi\,\partial\log\zeta\rangle_0}{t_R}
 \right)\tau .
\end{equation}
The next lemma gives the pointwise bounds needed to use this quadratic form. We state it for an arbitrary tensor. Let $A$ be a positive definite Hermitian form at a point $x$ of a chart, and
\[
 \Theta\in T_x^{*1,0}X\otimes\Lambda_x^{1,1}X .
\]
We use the norm $|\cdot|$ induced by $\gamma_0$ on the first factor and by $A$ on the second, and two contractions, both of which are $(1,0)$-forms: $\Tr_{\gamma_0}^{13}\Theta$ pairs the first factor with the antiholomorphic index of the second by means of $\gamma_0$, whilst $\Tr_A\Theta$ is the trace relative to $A$ within the second factor. For a $(1,0)$-form $\alpha$ at $x$, a positive number $R$ and $t_R=R+\Tr_{\gamma_0}A$ we define $\upsilon(\Theta,\alpha)$ by
\[
 t_R\,\upsilon(\Theta,\alpha)=|\Theta|^2+t_R|\alpha|_A^2
 -2\re\langle\Tr_{\gamma_0}^{13}\Theta,\alpha\rangle_A
 +n|\Tr_A\Theta|_0^2+\re\langle\Tr_A\Theta,\alpha\rangle_0 .
\]
\begin{lemma}\label{lemma:algebra}
There is a constant $C$, depending only on $n$, with the following property. Let $A$ be a positive definite Hermitian form at a point $x$ of a chart, let $R>0$ and $t_R=R+\Tr_{\gamma_0}A$. Then, for every tensor $\Theta$ and every $(1,0)$-form $\alpha$ as above,
\[
 \frac{R|\Theta|^2}{t_R^2}+\frac R{t_R}|\alpha|_A^2
 +\Big|\alpha-\frac{\Tr_{\gamma_0}^{13}\Theta}{t_R}\Big|_A^2
 +\frac{|\Tr_A\Theta|_0^2}{t_R}\le C\upsilon(\Theta,\alpha) .
\]
\end{lemma}
\begin{proof}
Write $t_0$ for $\Tr_{\gamma_0}A$. In the coordinates of the chart, let $\Theta_{ij\bar k}$ be the components of $\Theta$, the first index referring to the first factor. In the tensor inner product, pairing $\Theta$ with the tensor of components $\alpha_j A_{i\bar k}$ gives the pairing of the crossed contraction $\Tr_{\gamma_0}^{13}\Theta$ with $\alpha$ relative to $A$. To complete the square, put
\[
 \theta_{ij\bar k}=\Theta_{ij\bar k}-\alpha_jA_{i\bar k} .
\]
The two contractions of the subtracted tensor are $t_0\alpha$ and $\alpha$, and the square of its norm is $t_0|\alpha|_A^2$. Thus
\begin{gather*}
 |\theta|^2=|\Theta|^2-2\re\langle\Tr_{\gamma_0}^{13}\Theta,\alpha\rangle_A
 +t_0|\alpha|_A^2,\\
 |\Tr_A\Theta-\alpha|_0^2\le n|\theta|^2,\qquad
 |\Tr_{\gamma_0}^{13}\Theta-t_0\alpha|_A\le\sqrt{t_0}\,|\theta|,
\end{gather*}
where the two inequalities follow from the Cauchy--Schwarz inequality. Since $t_R=R+t_0$, completing the square leaves $R|\alpha|_A^2$:
\[
 t_R\,\upsilon(\Theta,\alpha)=|\theta|^2+R|\alpha|_A^2
 +n|\Tr_A\Theta|_0^2
 +\re\langle\Tr_A\Theta,\alpha\rangle_0 .
\]
Writing $\alpha=\Tr_A\Theta-(\Tr_A\Theta-\alpha)$ in the last term, Young's inequality and the bound for $\Tr_A\Theta-\alpha$ give
\[
 t_R\,\upsilon(\Theta,\alpha)\ge\tfrac12|\theta|^2+R|\alpha|_A^2
 +\Big(1+\frac n2\Big)|\Tr_A\Theta|_0^2 .
\]
This bounds the second and fourth terms of the assertion. For the first, we use $|\Theta|^2\le2|\theta|^2+2t_0|\alpha|_A^2$ with $t_0\le t_R$. For the third, the identity
\[
 t_R\Big(\alpha-\frac{\Tr_{\gamma_0}^{13}\Theta}{t_R}\Big)
 =R\alpha-(\Tr_{\gamma_0}^{13}\Theta-t_0\alpha)
\]
and the bound for $\Tr_{\gamma_0}^{13}\Theta-t_0\alpha$ give the result, since $R\le t_R$ and $t_0\le t_R$.
\end{proof}

We first make the formal substitution of the derivatives of $A_L$ in the lemma. Let $(\nabla^0)^{1,0}A_L$ be the part of type $(1,0)$ of the flat derivative of $A_L$,
i.e. the tensor with components $\partial_iA_{j\bar k}$. By the formula for $\db_0^*$ in Section~\ref{sec:translations}, its two contractions are
\begin{gather*}
 \Tr_{\gamma_0}^{13}(\nabla^0)^{1,0}A_L=-i\db_0^*A_L=t_R\iota,\qquad
 \Tr_{A_L}(\nabla^0)^{1,0}A_L=\partial\ell,\\
 \ell=\log\det\nolimits_{\gamma_0}A_L=-\frac2n\log a_0 .
\end{gather*}
Thus in the notation of \eqref{eqn:collected},
\[
 s=\partial\log t_R,\quad\iota=\frac{-i\db_0^*A_L}{t_R},\quad
 E_0=|(\nabla^0)^{1,0}A_L|^2,\quad
 \upsilon=\upsilon((\nabla^0)^{1,0}A_L,s),
\]
so that Lemma~\ref{lemma:algebra} reads
\begin{equation}\label{eqn:algebra}
 \frac{RE_0}{t_R^2}+\frac R{t_R}|s|_{A_L}^2+|s-\iota|_{A_L}^2
 +\frac{|\partial\ell|_0^2}{t_R}\le C\upsilon .
\end{equation}

We now return to the bounded variational limit $A_L$ at fixed $\rho$ and $L$ and identify the weak derivatives in these formulas. By Proposition~\ref{prop:interior}, $P=P_{\ac}$ and $A_L,a_0$ belong to $W^{1,2}_{\rm loc}$ in each chart, whilst $a_0,\zeta$ are locally bounded away from zero. In particular, the pairing of $(1,0)$-forms supplied by $P$ is $\langle\,,\rangle_{A_L}\,\tau_L$. Since $a_0$ is bounded away from zero, the Sobolev chain rule applied to $\ell=-(2/n)\log a_0$ gives
\begin{equation}\label{eqn:log}
 \ell\in W^{1,2}_{\rm loc},\qquad
 a_0\,\partial\ell=-\frac2n\,\partial a_0 .
\end{equation}
Almost everywhere,
\[
 \partial\ell=\Tr_{A_L}(\nabla^0)^{1,0}A_L .
\]
We differentiate through difference quotients. For $f$ in $W^{1,2}_{\rm loc}$, as $r$ tends to zero
\begin{equation}\label{eqn:quotient}
 \frac{f(x+rz)-f(x)}r\longrightarrow df_x(z)
\end{equation}
in $L^2(\lambda\otimes\eta_1)$ on compact sets.  For $\eta_1$ the mean of $z_j\bar z_k$ is $1/(n+1)$ if $j=k$ and zero otherwise, whilst the mean of $z_jz_k$ is zero; hence, for real $f$, the mean of $|df_x(z)|^2$ over $\eta_1$ is $\frac{2}{n+1}|\partial f|_0^2$.

The next lemma gives the limit of the scalar term of \eqref{eqn:test} uniformly in the test functions.
\begin{lemma}\label{lemma:scalar}
Fix a smooth positive $\rho$ and $L\ge L_0(\rho)$. Let $K$ be a compact subset of a chart, and consider the family of real $C^1$ functions $f$ supported in $K$ on which
\[
 \norm{\zeta f}_{L^\infty(\lambda)}+\norm{a_0\,\partial(\zeta f)}_{L^2(\lambda)}
\]
is bounded. Then, as $r\to0$, uniformly in $f$ in the family,
\begin{equation}\label{eqn:scalar}
 \frac1n\int f\zeta\,Q_r(a_0^2)\,\lambda
 \longrightarrow
 \re\int\langle\partial\ell,
 \partial f+f\,\partial\log\zeta\rangle_0\,\tau_L .
\end{equation}
The right-hand side is bounded uniformly in $f$.
\end{lemma}
\begin{proof}
We write $\tau$ for $\tau_L$. The increment of $a_0^2$ splits as
\[
 a_0(x+z)^2-a_0(x)^2
 =2a_0(x)\big(a_0(x+z)-a_0(x)\big)+\big(a_0(x+z)-a_0(x)\big)^2 .
\]
Averaging over $\eta_r$, rescaling the last term to the unit ball and using $Q_ra_0=\Delta_0 u_r$, we find
\begin{multline*}
 \int f\zeta\,Q_r(a_0^2)\,\lambda
 =-2\re\int\langle\partial u_r,
 a_0\partial(\zeta f)+\zeta f\,\partial a_0\rangle_0\,\lambda\\
 {}+(n+1)\int\zeta(x)f(x)\,\frac{|a_0(x+rz)-a_0(x)|^2}{r^2}\,
 \lambda\otimes\eta_1 .
\end{multline*}
On a neighbourhood of $K$, $\partial u_r=k_r*\partial a_0$ converges strongly to $\partial a_0$ in $L^2(\lambda)$. Replacing $\partial u_r$ by $\partial a_0$ gives two errors. With $L^2$ norms on this neighbourhood, Cauchy--Schwarz bounds their sum in absolute value by
\[
 2\norm{\partial u_r-\partial a_0}_{L^2(\lambda)}
 \big(\norm{a_0\partial(\zeta f)}_{L^2(\lambda)}
 +\norm{\zeta f}_{L^\infty(\lambda)}\norm{\partial a_0}_{L^2(\lambda)}\big).
\]
The bound tends to zero uniformly in $f$. In the second integral the squares of the difference quotients converge in $L^1(\lambda\otimes\eta_1)$ on $K$ by \eqref{eqn:quotient} and Cauchy--Schwarz. The error is bounded by the $L^1$ norm of the difference of the squares times $(n+1)\norm{\zeta f}_{L^\infty(\lambda)}$, so it too tends uniformly to zero. The mean of $|d(a_0)_x(z)|^2$ over $\eta_1$ is $\frac{2}{n+1}|\partial a_0|_0^2$. Thus in the limit the second integral cancels the contribution of $\zeta f\,\partial a_0$, leaving
\[
 \int f\zeta\,Q_r(a_0^2)\,\lambda
 \longrightarrow
 -2\re\int\langle\partial a_0,a_0\,\partial(\zeta f)\rangle_0\,\lambda .
\]
By \eqref{eqn:log} and the formula for $\tau$ in the chart,
\[
 \partial a_0=-\frac n2\,a_0\,\partial\ell,\qquad
 \tau=\zeta a_0^2\,\lambda ;
\]
hence the limit is $n$ times the right-hand side of \eqref{eqn:scalar}. It is the pairing in $L^2(\lambda)$ of $-2\,\partial a_0$ with $a_0\,\partial(\zeta f)$, so it is bounded on the family.
\end{proof}

We test \eqref{eqn:test} with the reciprocal of a smoothed trace. Smoothing is necessary: the function $\varphi/t_R$ is only in $W^{1,2}$, so its derivative is defined almost everywhere for $\gamma^n$, whereas in \eqref{eqn:test} the derivative of the test function is paired with $Y=P-N$, and the measure $q=|N|_\gamma$ can charge a set of volume zero. Fix a chart of the partition, with bump $\varphi=\psi^2$, and $R\ge1$. Put
\[
\begin{gathered}
 f=\frac\varphi{t_R},\qquad
 t_{R,r}=R+\Tr_{\gamma_0}U_r,\qquad
 s_r=\partial\log t_{R,r},\\
 \iota_r=\frac{-i\db_0^*U_r}{t_{R,r}},\qquad
 f_r=\frac\varphi{t_{R,r}} .
\end{gathered}
\]
The functions $f_r$ are nonnegative, since $t_{R,r}\ge R$, of class $C^1$, since $A_L$ is bounded and $k_r\in W^{1,1}$, and supported in the support of $\varphi$. Thus \eqref{eqn:test} holds with $f_r$ as the test function for all small $r$. Since
\begin{equation}\label{eqn:factor}
 \partial\Tr_{\gamma_0}U_r+2i\db_0^*U_r=t_{R,r}(s_r-2\iota_r),\qquad
 \partial f_r=\frac{\psi}{t_{R,r}}\,(2\,\partial\psi-\psi s_r),
\end{equation}
it reads
\begin{equation}\label{eqn:testdelta}
 \frac{n+1}{r^2}\loss_{f_r}(r)
 -\frac1n\int f_r\zeta\, Q_r(a_0^2)\,\lambda
 \le\re\int i\,t_{R,r}(s_r-2\iota_r)\wedge\db f_r\wedge Y
 +CL\int f_r\,q .
\end{equation}
Denote by $\pi_1,\pi_2$ the weak limits in $L^2(q)$ of $\partial\Tr_{\gamma_0}U_r$ and $-i\db_0^*U_r$ along a sequence of radii; the Sobolev derivatives of $A_L$ need not be defined on the singular part of $q$. All norms and weak limits are taken on a compact neighbourhood of the support of $\psi$.
\begin{lemma}\label{lemma:weaklimits}
There is a constant $C$ with the following property. Fix a smooth positive $\rho$, $L\ge L_0(\rho)$, $R\ge1$ and a chart of the partition. Then for small $r$ the functions $f_r$ form a family as in Lemma~\ref{lemma:scalar}. Moreover, along a sequence of radii $r$ decreasing to zero, $U_r$ converges to $A_L$ almost everywhere for $\lambda$ and for $q$, the difference quotients of $A_L$ converge almost everywhere for $\lambda\otimes\eta_1$ to the limit in \eqref{eqn:quotient}, the weak limits $\pi_1,\pi_2$ exist and satisfy
\begin{equation}\label{eqn:pi}
 \int(|\pi_1|_0^2+|\pi_2|_0^2)\,q\le CL^2\tau_L(X),
\end{equation}
and the following limits hold weakly:
\begin{gather}
 \psi\,\partial\Tr_{\gamma_0}U_r\rightharpoonup\psi\,\partial t_0,\qquad
 \db_0^*U_r\rightharpoonup\db_0^*A_L,\qquad
 \psi s_r\rightharpoonup\psi s\qquad\text{in }L^2(P);\label{eqn:weakP}\\
 a_0\,\partial f_r\rightharpoonup a_0\,\partial f
 \qquad\text{in }L^2(\lambda);\label{eqn:weaklambda}\\
 s_r\rightharpoonup\frac{\pi_1}{t_R},\qquad
 \partial f_r\rightharpoonup
 \frac{t_R\,\partial\varphi-\varphi\pi_1}{t_R^2}
 \qquad\text{in }L^2(q).\label{eqn:weakq}
\end{gather}
\end{lemma}
\begin{proof}
We write $A$ and $\tau$ for $A_L$ and $\tau_L$. On a compact neighbourhood of the support of $\psi$, \eqref{eqn:kernel} and the quadratic bound \eqref{eqn:quadratic} give for small $r$
\begin{equation}\label{eqn:local}
\begin{gathered}
 \norm{\db_0^*U_r}_{L^2(P)}^2+\norm{\nabla^0 U_r}_{L^2(q)}^2
 +\frac1{r^2}\norm{U_r-A}_{L^2(q)}^2\le CL^2\tau(X),\\
 \norm{a_0\,\nabla^0 U_r}_{L^2(\lambda)}+\norm{du_r}_{L^2(\lambda)}
 \le C_{L,\rho}.
\end{gathered}
\end{equation}
Here the bound for $a_0\,\nabla^0 U_r$ is the one against $f\tau$ in \eqref{eqn:kernel}, since $\tau=\zeta a_0^2\lambda$. Since $t_{R,r}\ge1$, we have
\[
 |\partial f_r|_0\le C(1+|\nabla^0 U_r|_0) .
\]
Thus the bound for $a_0\,\nabla^0 U_r$ in \eqref{eqn:local} and the local integrability of $a_0^2$ give
\[
 \norm{\zeta f_r}_{L^\infty(\lambda)}
 +\norm{a_0\,\partial(\zeta f_r)}_{L^2(\lambda)}
 \le C_{L,\rho}
\]
for all small $r$, which is the first assertion. Since the convergence in Lemma~\ref{lemma:scalar} is uniform on this family and the limit is uniformly bounded, the scalar term of \eqref{eqn:testdelta} is bounded for small $r$.

Since the loss is nonnegative, the left-hand side of \eqref{eqn:testdelta} is bounded below at fixed $L,\rho,R$. On the right, $|N|_\gamma=q$ and $\partial f_r$ satisfies the pointwise bound above, so the bound on $\nabla^0 U_r$ in $L^2(q)$ shows that the contribution of $N$ and the last term of \eqref{eqn:testdelta} are at most $C_{L,\rho}$. By \eqref{eqn:factor}, the contribution of $P$ is
\[
 \re\int\langle\psi s_r-2\psi\iota_r,
 2\,\partial\psi-\psi s_r\rangle_A\,\tau
 \le-\norm{\psi s_r}_{L^2(P)}^2
 +C_{L,\rho}\big(1+\norm{\psi s_r}_{L^2(P)}\big).
\]
Indeed, $\iota_r=-i\db_0^*U_r/t_{R,r}$ with $t_{R,r}\ge R\ge1$, so
\[
 \norm{\iota_r}_{L^2(P)}\le\norm{\db_0^*U_r}_{L^2(P)} ,
\]
which is bounded by \eqref{eqn:local}, and $\norm{\partial\psi}_{L^2(P)}^2\le C\norm P$. Comparing the two sides, we obtain for all small $r$
\begin{equation}\label{eqn:equal}
 \norm{\psi s_r}_{L^2(P)}\le C_{L,\rho,R}.
\end{equation}

We now choose a suitable sequence of radii for the weak limits. Since $A\in W^{1,2}_{\rm loc}$, the difference quotients of $A$ converge as in \eqref{eqn:quotient}, to $(\nabla^0 A)_x(z)$. Moreover $\nabla^0 U_r=k_r*\nabla^0 A$ converges to $\nabla^0 A$ in $L^2(\lambda)$, and $U_r\to A$ in $L^2(q)$ by \eqref{eqn:local}, where the limit is the representative of Proposition~\ref{prop:decomposition}. Choose radii decreasing to zero along which $U_r$ converges to $A$ almost everywhere for $\lambda$ and for $q$, $\nabla^0 U_r$ converges to $\nabla^0 A$ almost everywhere for $\lambda$, the difference quotients of $A$ converge almost everywhere for $\lambda\otimes\eta_1$, and $\partial\Tr_{\gamma_0}U_r$, $-i\db_0^*U_r$ converge weakly in $L^2(q)$; their limits are $\pi_1,\pi_2$. Both are contractions of $\nabla^0 U_r$, so \eqref{eqn:local} and the weak lower semicontinuity of the norm give \eqref{eqn:pi}. A bounded sequence in $L^2$ which converges almost everywhere converges weakly to the same limit. Since $P$ is absolutely continuous and $\psi\,\partial\Tr_{\gamma_0}U_r=t_{R,r}\psi s_r$ with $t_{R,r}\le R+CL$, the bounds \eqref{eqn:equal} and \eqref{eqn:local} therefore give the first two limits in \eqref{eqn:weakP}, and
\[
 a_0\,\partial\Tr_{\gamma_0}U_r\rightharpoonup a_0\,\partial t_0
\]
weakly in $L^2(\lambda)$. The factors $1/t_{R,r}$ are bounded by one and converge to $1/t_R$ almost everywhere for $\lambda$ and for $q$. Multiplication by bounded factors converging almost everywhere preserves weak convergence in $L^2$, since their products with each fixed $L^2$ function converge strongly. Hence \eqref{eqn:factor}, the limits already obtained and the definition of $\pi_1$ give the last limit in \eqref{eqn:weakP}, \eqref{eqn:weaklambda} and \eqref{eqn:weakq} as $r$ tends to zero, with $s$ defined almost everywhere as above.
\end{proof}

We bound the Chern derivative of $A_L$ on sets of bounded trace, and the derivative of $\log t$ on level sets of the trace, in terms of $\tau_L(X)$ and $I_L$. For fixed $\rho$ these bounds are uniform in $L\ge L_0(\rho)$ and, for the second, in $R\ge1$. Indeed, by the second inequality of Corollary~\ref{cor:comparison} and the definition of $I_L$,
\[
 \tau_L(X)\le\int m(\omega_0)\,\rho\,\gamma^n,\qquad
 I_L\le\norm{\partial\log\rho}_{L^\infty(\gamma^n)}^2\,\tau_L(X).
\]
We keep $\tau_L(X)$ and $I_L$ in the estimates because in Section~\ref{sec:density} we apply them to varying $\rho$, for which $I_L$ stays bounded but $\norm{\partial\log\rho}_{L^\infty(\gamma^n)}$ need not:
\begin{proposition}\label{prop:weighted}
There is a constant $C$ and, for each $H\ge1$, a constant $C_H$ such that, for every smooth positive $\rho$, every $L\ge L_0(\rho)$ and every $R\ge1$,
\begin{align*}
 \int_{\{t\le H\}}|\nabla A_L|_\gamma^2\,\tau_L&\le C_H(\tau_L(X)+I_L),\\
 \int_{\{R<t<2R\}}|\partial\log t|_{A_L}^2\,\tau_L
 &\le C\left(\tau_L(X)+\frac{I_L}R\right).
\end{align*}
\end{proposition}
\begin{proof}
We write $A$, $\tau$ and $I$ for $A_L$, $\tau_L$ and $I_L$. We first prove that, for each finite partition of unity by squares as above and each choice of the flat metrics, there is a constant $C$ such that, for every smooth positive $\rho$, every $L\ge L_0(\rho)$ and every $R\ge1$,
\begin{equation}\label{eqn:target}
 \sum\int\varphi\left(\frac{RE_0}{t_R^2}
 +\frac{R|\partial t_0|_A^2}{t_R^3}\right)\tau
 \le C\left(\tau(X)+\frac IR\right),
\end{equation}
where the sum is over the elements of the partition, and $t_0$, $t_R$ and $E_0$ are formed with the flat metric of its chart. We prove \eqref{eqn:target} for smooth data with $Y=P$ in step~\ref{step:smooth}. To justify the computation at Sobolev regularity we take successive limits in the pairing with $P$ (step~\ref{step:pairing}), estimate the terms against $q$ (step~\ref{step:normal}), pass to the limit in the scalar term and the loss (step~\ref{step:loss}), and integrate the logarithm by parts against $Y$ (step~\ref{step:log}). In step~\ref{step:intrinsic} we apply \eqref{eqn:target} with several flat metrics in each chart, so that the intrinsic trace $t$ is a combination of the flat traces with smooth coefficients; this gives the two intrinsic bounds.

\step\label{step:smooth} For smooth positive definite pluriclosed $A$ with $Y=P$ closed and absolutely continuous, the calculation leading to \eqref{eqn:collected} gives the integral of $\varphi\upsilon$ against $\tau$ in each chart. On the right there remain the terms containing $\partial\varphi$ or $\partial\log\zeta$. By \eqref{eqn:algebra}, $\upsilon$ controls $s-\iota$ and $|\partial\ell|_0^2/t_R$. The coefficient $R/t_R$ of $|s|_A^2$ can be arbitrarily small at large trace, even for fixed $R$. We therefore write
\[
 s-2\iota=2(s-\iota)-\partial\log(t_R/R),
\]
and integrate the logarithmic derivative by parts, using that $P$ is closed:
\begin{equation}\label{eqn:logsmooth}
 -\re\int i\,\partial\log(t_R/R)\wedge\db\varphi\wedge P
 =\int\log(1+t_0/R)\,i\partial\db\varphi\wedge P .
\end{equation}
Since $t_0$ and $t$ are comparable, replacing $\log(1+t_0/R)$ by $\log(1+t/R)$ costs at most $C\norm P$, which is at most $C\tau(X)$ by Corollary~\ref{cor:comparison}. The function $\log(1+t/R)$ is the same in all charts, and the forms $i\partial\db\varphi$ sum to zero; hence its integral against $P$ cancels on summing over the partition. Summing \eqref{eqn:collected}, we obtain
\[
 \sum\int\varphi\upsilon\,\tau\le C\tau(X)
 +\sum\re\int\bigg(
 2\langle s-\iota,\partial\varphi\rangle_A
 +\frac{\langle\partial\ell,
 \partial\varphi+\varphi\,\partial\log\zeta\rangle_0}{t_R}
 \bigg)\tau .
\]
Since $|\partial\varphi|_0\le C\sqrt\varphi$, $t_R\ge R$ and $\partial\log\zeta-(n+1)\partial\log\rho$ is bounded independently of $\rho$, Young's inequality and \eqref{eqn:algebra} bound each integrand on the right by
\[
 \tfrac12\varphi\upsilon+C\left(\Tr_A\gamma
 +\frac{1+|\partial\log\rho|_\gamma^2}{R}\right).
\]
The integral of $\Tr_A\gamma$ against $\tau$ is the mass $\norm P$ of $P$ with respect to $\gamma$, which is at most $C\tau(X)$. Absorbing, we obtain
\begin{equation}\label{eqn:upsilon}
 \sum\int\varphi\upsilon\,\tau\le C\left(\tau(X)+\frac IR\right),
\end{equation}
and \eqref{eqn:target} follows from the first two terms of \eqref{eqn:algebra}, since
\[
 \frac R{t_R}|s|_A^2=\frac{R|\partial t_0|_A^2}{t_R^3} .
\]

\step\label{step:pairing} We now return to $A=A_L$, with $A$ and $a_0$ in $W^{1,2}_{\rm loc}$ and $Y=P-N$. Fix one chart and let $r$ and $\delta$ range independently over the sequence of Lemma~\ref{lemma:weaklimits}. To recover \eqref{eqn:reciprocal} as an inequality we apply \eqref{eqn:test} at radius $r$ with test function $f_\delta$. Since all $f_\delta$ are supported in the support of $\varphi$, this gives for all sufficiently small $r$ and $\delta$
\[
 \frac{n+1}{r^2}\loss_{f_\delta}(r)
 -\frac1n\int f_\delta\zeta\, Q_r(a_0^2)\,\lambda
 \le\re\int i\,t_{R,r}(s_r-2\iota_r)\wedge\db f_\delta\wedge Y
 +CL\int f_\delta\,q .
\]
We first let $r$ tend to zero at fixed $\delta$, and then let $\delta$ tend to zero. By \eqref{eqn:factor}, the two factors of the pairing against $P$ are
\[
 \psi\,(\partial\Tr_{\gamma_0}U_r+2i\db_0^*U_r),\qquad
 \frac{2\,\partial\psi-\psi s_\delta}{t_{R,\delta}} .
\]
The first does not depend on $\delta$ and converges weakly in $L^2(P)$ as $r$ tends to zero; the second does not depend on $r$ and converges weakly in $L^2(P)$ as $\delta$ tends to zero, in both cases by \eqref{eqn:weakP} and, for the second, because the factors $1/t_{R,\delta}$ are bounded and converge almost everywhere. In each limit the other factor is a fixed element of $L^2(P)$, so the iterated limit is the pairing of the limits,
\[
 \re\int\left\langle\psi\,(\partial t_0+2i\db_0^*A),
 \frac{2\,\partial\psi-\psi s}{t_R}\right\rangle_A\tau
 =\re\int\langle s-2\iota,\partial\varphi-\varphi s\rangle_A\,\tau .
\]

\step\label{step:normal} We take the limits in the same order against $N$, whose density with respect to $q$ is bounded. By the definition of $\pi_1,\pi_2$ and \eqref{eqn:weakq}, the limits of the two original factors, before redistributing $\psi$, are
\[
 \pi_1-2\pi_2,\qquad\frac{t_R\,\partial\varphi-\varphi\pi_1}{t_R^2} .
\]
Together with the limit $CL\int f\,q$ of the last term of the test inequality, the terms against $q$ are therefore at most
\begin{equation}\label{eqn:normal}
 C\int\left(1+\frac{|\pi_1|_0^2+|\pi_2|_0^2}{t_R^2}+\frac L{t_R}\right)q
 \le C\left(q(X)+\frac{L^2\tau(X)}{(R+L)^2}\right)\le C\tau(X)
\end{equation}
in absolute value. Indeed, $|A|_\gamma=L$ and $A$ is semipositive almost everywhere for $q$, so there is $c_0>0$ with
\[
 t_R=R+t_0\ge c_0(R+L)
\]
almost everywhere for $q$. The first inequality then follows from the bound $CL^2\tau(X)$ of \eqref{eqn:pi} for the squared norms of $\pi_1,\pi_2$ in $L^2(q)$, and the second from the bound $L\,q(X)\le C\tau(X)$ of Corollary~\ref{cor:comparison}.

\step\label{step:loss} On the left of the test inequality, Lemma~\ref{lemma:scalar} applies to the family $f_\delta$ by Lemma~\ref{lemma:weaklimits}: as $r$ tends to zero, the scalar term converges to
\[
 -\re\int\langle\partial\ell,
 \partial f_\delta+f_\delta\,\partial\log\zeta\rangle_0\,\tau .
\]
As $\delta$ tends to zero, $a_0\,\partial f_\delta$ converges weakly by \eqref{eqn:weaklambda} and is paired with the fixed $\zeta a_0\,\partial\ell$, which lies in $L^2(\lambda)$ because $a_0\,\partial\ell$ is a constant multiple of $\partial a_0$ by \eqref{eqn:log}, whilst $f_\delta\to f$ boundedly. For the loss, we discard the part against $q$ and rescale to the unit ball:
\[
 \frac{n+1}{r^2}\loss_{f_\delta}(r)\ge(n+1)\int
 f_\delta(x)\,\frac{e(A(x),B_{rz}(x))}{r^2}\,\tau\otimes\eta_1 .
\]
By \eqref{eqn:taylor} with $w=B_{rz}(x)-A(x)$, the convergence of the difference quotients of $A$ gives, at almost every $(x,z)$, the limit
\[
 \tfrac12\big|(\nabla^0 A)_x(z)\big|_A^2
 +\tfrac n2\big(\Tr_A(\nabla^0 A)_x(z)\big)^2
\]
as $r$ tends to zero. Here the derivative is in the real direction $z$, and the trace is the derivative of $\ell$ in this direction. The mean of the limit over $\eta_1$ is $\frac{1}{n+1}(E_0+n|\partial\ell|_0^2)$. We apply Fatou's lemma twice, first as $r$ tends to zero and then to the limit weighted by $f_\delta$. Altogether we obtain
\begin{multline*}
 \int f(E_0+n|\partial\ell|_0^2)\,\tau
 -\re\int\langle\partial\ell,\partial f+f\,\partial\log\zeta\rangle_0\,\tau\\
 \le\re\int\langle s-2\iota,\partial\varphi-\varphi s\rangle_A\,\tau
 +C\tau(X) ,
\end{multline*}
which is \eqref{eqn:reciprocal} as an inequality with an error from $q$; the first integral is finite by the inequality itself. Since $t_R\,\partial f=\partial\varphi-\varphi s$ almost everywhere, the algebra which led from \eqref{eqn:reciprocal} to \eqref{eqn:collected} gives
\[
 \int\varphi\upsilon\,\tau\le C\tau(X)
 +\re\int\left(\langle s-2\iota,\partial\varphi\rangle_A
 +\frac{\langle\partial\ell,
 \partial\varphi+\varphi\,\partial\log\zeta\rangle_0}{t_R}
 \right)\tau ,
\]
where every term is finite: $E_0$, $|\partial\ell|_0^2$, $|s|_A^2$ and $|\db_0^*A|_A^2$ are integrable against $\varphi\tau$. No constant from the bound at equal radii occurs.

\step\label{step:log} To replace \eqref{eqn:logsmooth}, we use closedness of $Y$. First, using
\[
 \partial\varphi=2\psi\,\partial\psi,\qquad
 \partial\log(t_{R,\delta}/R)=s_\delta ,
\]
the last limit in \eqref{eqn:weakP} gives
\[
 -\re\int i\,\partial\log(t_R/R)\wedge\db\varphi\wedge P
 =-\lim_{\delta\to0}\re\int i\,s_\delta\wedge\db\varphi\wedge P .
\]
Inside the limit write $P=Y+N$. For the term with $s_\delta$ against $N$ we bound the weak limit, since the lower bound for $t_R$ against $q$ need not hold for $t_{R,\delta}$. By \eqref{eqn:weakq} the term tends to
\[
 -\re\int i\,\frac{\pi_1}{t_R}\wedge\db\varphi\wedge N,
\]
whose absolute value is at most $C\tau(X)$ by \eqref{eqn:normal} and the bound on the density of $N$ with respect to $q$. To the contribution of $Y$ we apply closedness at fixed $\delta$:
\[
 -\re\int i\,s_\delta\wedge\db\varphi\wedge Y
 =\int\log(t_{R,\delta}/R)\,i\partial\db\varphi\wedge Y ,
\]
by Stokes' theorem and smooth approximation of the $C^1$ logarithm. Now write $Y=P-N$ in this integral. Since $R\ge1$,
\[
 R\le t_{R,\delta}\le R+CL,\qquad 0\le\log(t_{R,\delta}/R)\le CL,
\]
so the term containing the undifferentiated logarithm against $N$ is bounded at each radius by $CL\,q(X)\le C\tau(X)$ in absolute value, by Corollary~\ref{cor:comparison}. There remains
\[
 \int\log(t_{R,\delta}/R)\,i\partial\db\varphi\wedge P
 \longrightarrow\int\log(1+t_0/R)\,i\partial\db\varphi\wedge P
\]
by bounded convergence, $P$ being absolutely continuous. Thus \eqref{eqn:logsmooth} holds up to an error which is at most $C\tau(X)$ in absolute value. The rest of the smooth case only uses \eqref{eqn:algebra}, which holds almost everywhere, and the identity
\[
 \int\Tr_A\gamma\,\tau=\norm P\le C\tau(X),
\]
which holds by Propositions~\ref{prop:decomposition} and~\ref{prop:interior} and Corollary~\ref{cor:comparison}. It therefore gives the bound \eqref{eqn:upsilon} for the integrals of $\varphi\upsilon$, and hence the target inequality \eqref{eqn:target}.

\step\label{step:intrinsic} The inequality \eqref{eqn:target} bounds in the norm of $A$ only the derivatives of flat traces; we therefore write $t$ as a combination of flat traces. Choose constant positive definite Hermitian forms $\{\tilde\gamma_i\}$ on $\C^n$ such that $\{\tilde\gamma_i^{-1}\}$ is a basis of the space of Hermitian matrices; if we further assume that $(\tilde\gamma_i)^n=\gamma_0^n$, $\gamma_0$ can be replaced by any $\tilde\gamma_i$ in \eqref{eqn:target}. We fix a partition of unity by squares subordinate to the atlas, and apply \eqref{eqn:target} to it once for each $\tilde\gamma_i$.

For the first bound one of these metrics suffices. On $\{t\le H\}$ we have $t_0\le CH$ in each chart on the support of its bump. Since $A\le t_0\gamma_0$, replacing $A$ by $\gamma_0$ on the last two indices of $(\nabla^0)^{1,0}A$ multiplies the norm by at most $t_0$, and the connection coefficients are bounded. Hence $|\nabla A|_\gamma^2\le C_H(1+E_0)$, giving the first bound at $R=1$.

In the chosen basis the coefficients of $\gamma^{-1}$ are smooth with bounded first derivatives on the bump support. Contracting $A$ with $\gamma^{-1}$ gives $t$, and contracting it with each $\gamma_0^{-1}$ gives the corresponding $t_0$. Thus $t$ is a linear combination of the $t_0$ with these coefficients. On $\{R<t<2R\}$ every $t_R$ is comparable to $R$. Differentiating and applying the Cauchy--Schwarz inequality gives
\[
 |\partial\log t|_A^2
 \le C\sum\frac{R|\partial t_0|_A^2}{t_R^3}+C\Tr_A\gamma ,
\]
where the sum is over the flat metrics of the chart and the last term comes from differentiating the coefficients, since $t_0/t$ is bounded. Multiplying by the functions of the partition and summing, we obtain the second bound, since $\int\Tr_A\gamma\,\tau\le C\tau(X)$.
\end{proof}

\section{The prescribed volume}
\label{sec:volume}
We now let $L$ tend to infinity at fixed smooth $\rho$; the forms $A_L$ converge in measure to $A_\rho$ (Lemma~\ref{lemma:limit}). We call the exterior derivative $\partial \beta$ of type $(2,1)$ of a real $(1,1)$-form $\beta$ its \dfn{torsion}.

Balancedness fixes the integral of the trace: by Stokes' theorem,
\begin{equation}\label{eqn:trace}
 \int_X\Tr_\gamma\omega\,\gamma^n
 =n\int_X\omega_0\wedge\gamma^{n-1}
 \qquad(\omega\in\Spos),
\end{equation}
and the same holds for $A_L$ by convergence in $L^1$ of a maximizing sequence. We compare the forms $A_L$ for different values of $L$ through their relative eigenvalues. For positive forms $b,b'$ at a point, a basis which is orthonormal for $b$ and diagonalizes $b'$ shows that
\begin{equation}\label{eqn:relative}
 |b'-b|_\gamma\le\Tr_\gamma b\,\max_x|x-1| ,
\end{equation}
where $x$ ranges over the eigenvalues of $b^{-1}b'$. Recall that $a_L=\sqrt{m(A_L)}$, so that $a_L^2\,\rho\,\gamma^n=\tau_L$. We put
\[
 a=\sqrt{m(A_\rho)}
\]
for the limit $A_\rho$ of the next lemma.

\begin{lemma}\label{lemma:limit}
Let $\rho$ be smooth. There is a measurable section $A_\rho$ of $\Lr$, positive definite almost everywhere, such that as $L\to+\infty$
\begin{equation}\label{eqn:limit}
\begin{gathered}
 A_L\to A_\rho\ \text{in measure},\quad
 a_L\to a\ \text{in }L^2(\rho\,\gamma^n),\\
 m(A_L)\to m(A_\rho)\ \text{in }L^1(\rho\,\gamma^n).
\end{gathered}
\end{equation}
Furthermore, there is a sequence in $\Spos$ converging in measure to $A_\rho$.
\end{lemma}
\begin{proof}
Let $L<\bar L$. Since $\Spos_L\subseteq\Spos_{\bar L}$, the second inequality in \eqref{eqn:compare} applies to a maximizing sequence $\omega_j$ in $\Spos_L$ with $\bar L$ in place of $L$:
\[
 \int e(A_{\bar L},\omega_j)\,\tau_{\bar L}
 \le\frac1n\left(\int m(\omega_j)\,\rho\,\gamma^n-\tau_{\bar L}(X)\right).
\]
On the right,
\[
 \int m(\omega_j)\,\rho\,\gamma^n=-n\mathcal M_\rho(\omega_j)\longrightarrow-ns_L=\tau_L(X) .
\]
Passing to a subsequence converging to $A_L$ almost everywhere and applying Fatou's lemma, we obtain
\[
 \int e(A_{\bar L},A_L)\,\tau_{\bar L}
 \le\frac{\tau_L(X)-\tau_{\bar L}(X)}n .
\]
The numbers $\tau_L(X)$ decrease to a finite limit as $L$ increases, so the right-hand side tends to zero as $L$ tends to infinity, uniformly in $\bar L>L$. We use this twice. First, the inequality \eqref{eqn:roots} between the square roots of $m$ and the gap $e$, applied to $A_{\bar L}$ and $A_L$ and integrated against $\rho\,\gamma^n$, gives
\[
 \norm{a_L-a_{\bar L}}_{L^2(\rho\,\gamma^n)}^2
 \le n\int e(A_{\bar L},A_L)\,\tau_{\bar L}
 \le\tau_L(X)-\tau_{\bar L}(X),
\]
so the $a_L$ are Cauchy in $L^2(\rho\,\gamma^n)$. Second, the decomposition \eqref{eqn:gap} of $e$ into two nonnegative terms gives
\[
 e(A_{\bar L},A_L)\ge\Tr\Phi\big(A_{\bar L}^{-1}A_L\big),
 \qquad\Phi(x)=x-\log x-1 .
\]
Fix $H>0$. Where $\Tr_\gamma A_{\bar L}\le H$, the density $\tau_{\bar L}/\gamma^n$ is bounded below by $c_{H,\rho}>0$. Since $\Phi$ is bounded away from zero outside any neighbourhood of one, on these sets the eigenvalues of $A_{\bar L}^{-1}A_L$ tend to one in measure. By \eqref{eqn:relative}, $|A_L-A_{\bar L}|_\gamma$ tends to zero in measure where $\Tr_\gamma A_{\bar L}\le H$. The complement of this set has volume at most $C/H$ by the trace identity \eqref{eqn:trace}. Thus the $A_L$ are Cauchy in measure, and we define $A_\rho$ as their limit. By Fatou's lemma, with $m$ extended by infinity at rank loss, $A_\rho$ is positive definite almost everywhere. Hence $a_L$ converges to $a$ in measure, and this identifies the limit in $L^2(\rho\,\gamma^n)$; squaring, we obtain the last convergence in \eqref{eqn:limit}.

For each integer $L\ge L_0(\rho)$ choose by Lemma~\ref{lemma:capped} an element of $\Spos_L$ within $1/L$ of $A_L$ in the metric $\int\min(1,|\cdot|_\gamma)\,\gamma^n$ of convergence in measure. These forms converge in measure to $A_\rho$.
\end{proof}

For each smooth $\rho$ we fix a sequence in $\Spos$ converging in measure to $A_\rho$, and call its elements the \dfn{smooth approximants} of $A_\rho$.

We return to fixed $L$. Set
\[
 F=(n+1)\log\frac{A_L^n}{\rho\,\gamma^n},
\]
so that $e^{-F}A_L^n=\tau_L$. For a positive Hermitian form $b$ at a point, denote by $*_b$ its complex-linear Hodge star. For $0<H<L$ and $c>0$ put
\[
 E_{H,c}=\{t\le H,\ A_L^n\ge c\rho\,\gamma^n\}.
\]
On this set the bounds on the trace and on the determinant keep $A_L$ in a compact subset of the positive definite cone.
\begin{lemma}\label{lemma:torsionid}
Almost everywhere on $\{\Tr_\gamma A_L<L\}$,
\begin{equation}\label{eqn:contraction}
 \Lambda_{A_L}\partial A_L=\partial F,\qquad
 |\partial F|_{A_L}^2\le(n-1)|\partial A_L|_{A_L}^2 .
\end{equation}
Moreover, let $0<H<L$ and $c>0$, and let $f$ be a bounded real function in $W^{1,2}(X)$ which vanishes almost everywhere outside $E_{H,c}$. Then
\begin{equation}\label{eqn:torsiontest}
 \int f|\partial A_L|_{A_L}^2\,\tau_L
 =\int\langle\partial F,\partial f\rangle_{A_L}\,\tau_L .
\end{equation}
\end{lemma}
\begin{proof}
We write $A$ and $\tau$ for $A_L$ and $\tau_L$. By the formula for $P_{\ac}$, Proposition~\ref{prop:interior} shows that $e^{-F}A^{n-1}$ is $\partial$-closed on $\{t<L\}$, i.e.
\[
 \partial A\wedge A^{n-2}=\frac{\partial F\wedge A^{n-1}}{n-1} .
\]
The pointwise calculation in Section~\ref{sec:variational} gives $\Lambda_A\partial A=\partial F$. Thus $\partial A-\partial F\wedge A/(n-1)$ is primitive and orthogonal to $\partial F\wedge A$, which gives the inequality in \eqref{eqn:contraction}. Since $n\ge3$, the Hodge star $*_A$ acts on primitive $(2,1)$-forms as the wedge product with $iA^{n-3}/(n-3)!$, and sends $\alpha\wedge A$ to $-i\alpha\wedge A^{n-2}/(n-2)!$ for a $(1,0)$-form $\alpha$. Hence
\[
 *_A\partial A=i\left(\partial A\wedge\frac{A^{n-3}}{(n-3)!}
 -\partial F\wedge\frac{A^{n-2}}{(n-2)!}\right)
\]
on $\{t<L\}$, and for a real function $f$ we obtain there
\[
 \partial\left(fe^{-F}\frac{A^{n-2}}{(n-2)!}\right)
 =ie^{-F}*_A(\partial f\wedge A-f\,\partial A).
\]
Let $f$ be as in the statement. By locality of Sobolev derivatives, $df$ also vanishes almost everywhere outside $E_{H,c}$, which is contained in $\{t<L\}$. On $E_{H,c}$ the form $A$ lies in a compact subset of the positive definite cone; extending the factor depending on $A$ smoothly from this subset, we see that $fe^{-F}A^{n-2}$ is bounded and in $W^{1,2}$. Since $A$ is pluriclosed in the sense of distributions, one integration by parts shows that the integral of the $\partial$-derivative of a smooth test form wedged with $\db A$ vanishes. Both factors are in $L^2$, so smooth approximation of the test form in $W^{1,2}$ gives the same conclusion for $fe^{-F}A^{n-2}/(n-2)!$. Thus the wedge product of the last display with $\db A$ has integral zero. By the definition of the Hodge star and $e^{-F}A^n=\tau$, this integral is a constant multiple of the first integral in
\[
 \int\langle\partial f\wedge A-f\,\partial A,\partial A\rangle_A\,\tau
 =\int\langle\partial f,\partial F\rangle_A\,\tau
 -\int f|\partial A|_A^2\,\tau ,
\]
where the equality holds because $\Lambda_A$ is the adjoint of the wedge product with $A$. Hence both sides vanish. Since $\int f|\partial A|_A^2\,\tau$ is real, so is the other integral, which gives \eqref{eqn:torsiontest}.
\end{proof}

Fix a smooth nonincreasing function $\xi$ on $\R$ equal to one on $(-\infty,1]$ and zero on $[2,\infty)$.
\begin{lemma}\label{lemma:torsion}
For every $H>0$,
\[
 \lim_{L\to+\infty}\int_{\{\Tr_\gamma A_L\le H\}}
 |\partial A_L|_{A_L}^2\,\tau_L=0 .
\]
Furthermore, $A_\rho^n=c_\rho\rho\,\gamma^n$ almost everywhere for some constant $0<c_\rho<\infty$.
\end{lemma}
\begin{proof}
In the estimates for fixed $L$ we write $A$ and $\tau$ for $A_L$ and $\tau_L$. For $L\ge\max\{8,L_0(\rho)\}$ put
\[
 \chi=\xi\Big(\frac{3\log t}{\log L}\Big),
\]
so that $\chi$ equals one where $t\le L^{1/3}$ and vanishes where $t\ge L^{2/3}$. By Proposition~\ref{prop:weighted} and the bounds for $\tau(X)$ and $I_L$ that precede it, the integral of $|\partial\log t|_A^2$ against $\tau$ on each level set $\{R<t<2R\}$ with $R\ge1$ is at most $C_\rho$. We have
\[
 \partial\chi=\frac{3}{\log L}\,
 \xi'\Big(\frac{3\log t}{\log L}\Big)\,\partial\log t,
\]
supported in $L^{1/3}\le t\le L^{2/3}$. Starting with $R=L^{1/3}$ and doubling it at each step covers this range by $O(\log L)$ level sets and their boundaries. Since $dt$ vanishes almost everywhere on each set $\{t=2^kR\}$, summing gives
\[
 \int|\partial\chi|_A^2\,\tau\le\frac{C_\rho}{\log L} .
\]

For the torsion, let $\eps>0$ and $0<\delta<1$, and put
\[
 w=\min\Big(1,\frac{A^n}{\eps\rho\,\gamma^n}\Big).
\]
We apply Lemma~\ref{lemma:torsionid} with $H=L^{2/3}$, $c=\eps\delta$ and
\[
 f=\chi^2(w-\delta)_+ .
\]

The function $f$ vanishes outside $E_{H,c}$: where it is nonzero, both $\chi$ and $w-\delta$ are positive, so that
\[
 t<L^{2/3},\qquad A^n>\eps\delta\rho\,\gamma^n .
\]
Moreover, $f$ is bounded, and it belongs to $W^{1,2}(X)$, since $f$ is a Lipschitz function of the point and of $A$ on a compact subset of the positive definite cone. By the chain rule and locality,
\[
 \partial w=\one_{\{w<1\}}\frac{w\,\partial F}{n+1},\qquad
 \partial f=2\chi(w-\delta)_+\partial\chi
 +\one_{\{\delta<w<1\}}\frac{\chi^2w\,\partial F}{n+1} .
\]
At fixed $\eps,L,\rho$ the integral $\int w|\partial F|_A^2\,\tau$ is finite. Indeed, $w$ is at most a constant multiple of the determinant of $A$ relative to $\gamma$, which cancels the denominator of $A^{-1}$, and the adjugate of $A$ is bounded since $|A|_\gamma\le L$. Hence
\[
 w|\partial F|_A^2\le C_{\eps,L,\rho}|\partial F|_\gamma^2 .
\]
Moreover, the bound $|A|_\gamma\le L$ bounds $A^n/(\rho\,\gamma^n)$ above, so $a_L=e^{-nF/(2(n+1))}$ is bounded away from zero. By Proposition~\ref{prop:interior} and the Sobolev chain rule for $\log a_L$, we have
\begin{equation}\label{eqn:root}
 \partial a_L=-\frac n{2(n+1)}\,a_L\,\partial F,\qquad
 \int|\partial F|_\gamma^2\,\tau
 =\frac{4(n+1)^2}{n^2}\int|\partial a_L|_\gamma^2\,\rho\,\gamma^n<\infty .
\end{equation}
Since $(w-\delta)_+\le w\le1$, the mixed term is bounded in absolute value by
\[
 2w|\partial F|_A|\partial\chi|_A
 \le w|\partial F|_A^2+|\partial\chi|_A^2 .
\]
Both terms on the right are integrable against $\tau$ by the preceding argument and the estimate for the trace cutoff. Let $\delta$ decrease to zero in \eqref{eqn:torsiontest}, by monotone convergence on the left and dominated convergence on the right; in particular the left-hand side has a finite limit $\mathcal T_\eps$, and
\[
 \mathcal T_\eps=\int\chi^2w|\partial A|_A^2\,\tau
 =\frac1{n+1}\int_{\{w<1\}}\chi^2w|\partial F|_A^2\,\tau
 +2\int\chi w\langle\partial F,\partial\chi\rangle_A\,\tau .
\]
Since $w^2\le w$, the inequality $|\partial F|_A^2\le(n-1)|\partial A|_A^2$ of \eqref{eqn:contraction} and the Cauchy--Schwarz inequality give
\[
 \mathcal T_\eps\le\frac{n-1}{n+1}\,\mathcal T_\eps
 +2\sqrt{(n-1)\mathcal T_\eps}
 \left(\int|\partial\chi|_A^2\,\tau\right)^{1/2}.
\]
The factor $(n-1)/(n+1)$ is the one produced by the exponent $-n$ in the definition of $m$, through the coefficient $n+1$ of $F$; it is less than one, so we can absorb the first term on the right, and obtain $\mathcal T_\eps\le C_\rho/\log L$. Let $\eps$ decrease to zero by monotone convergence. This gives
\[
 \int\big(|\partial\chi|_A^2+\chi^2|\partial A|_A^2\big)\,\tau
 \le\frac{C_\rho}{\log L} ,
\]
which proves the first assertion, since $\chi$ equals one on $\{t\le H\}$ as soon as $L\ge H^3$.

For the second assertion, the product $\chi a_L$ is in $W^{1,1}$, and \eqref{eqn:contraction} holds on the support of $\chi$. By the trace identity \eqref{eqn:trace} for $A_L$, the integral of $t$ is independent of $L$. Since $a_L^2\,\rho\,\gamma^n=\tau$ and $|\alpha|_\gamma\le\sqrt t\,|\alpha|_A$ for $(1,0)$-forms $\alpha$, the Cauchy--Schwarz inequality, \eqref{eqn:root} and the bound just obtained give
\[
 \norm{d(\chi a_L)}_{L^1(\gamma^n)}
 \le C_\rho\left(\int t\,\gamma^n\right)^{1/2}
 \left(\int (|\partial\chi|_A^2+\chi^2|\partial A|_A^2)\,\tau\right)^{1/2}
 \le \frac{C_\rho}{\sqrt{\log L}} ,
\]
which tends to zero as $L\to+\infty$. By Lemma~\ref{lemma:limit}, $a_L\to a$ in $L^2(\rho\,\gamma^n)$, whilst the bounded cutoffs converge to one in measure, since $\{\chi<1\}$ has volume at most $C/L^{1/3}$ by the same identity. Hence $\chi a_L\to a$ in $L^1$. Thus $a=\sqrt{m(A_\rho)}$ has zero distributional derivative and is constant, $X$ being connected. It is finite and positive almost everywhere, which gives $c_\rho$.
\end{proof}

We identify the constant by comparison with $\Spos$:
\begin{proposition}\label{prop:volume}
Let $\rho_1,\rho_2$ be smooth. Then:
\begin{enumerate}
\item\label{enum:comparison} for every $\omega\in\Spos$,
\[
 \int\Tr_{A_{\rho_1}}\omega\,\rho_1\,\gamma^n\le n ;
\]
\item\label{enum:entropy} the relative endomorphism $A_{\rho_1}^{-1}A_{\rho_2}$ satisfies
\[
 \int\Tr\Phi\big(A_{\rho_1}^{-1}A_{\rho_2}\big)\,\rho_1\,\gamma^n
 \le\int\log\frac{\rho_1}{\rho_2}\,\rho_1\,\gamma^n ;
\]
\item\label{enum:volume} the supremum $V=\sup_{\omega\in\Spos}\int_X\omega^n$ is finite, and $A_{\rho_1}^n=V\rho_1\,\gamma^n$ almost everywhere.
\end{enumerate}
\end{proposition}
\begin{proof}
We prove the three parts in order, with $c_{\rho_1}$ and $c_{\rho_2}$ the constants of Lemma~\ref{lemma:torsion} for $\rho_1$ and $\rho_2$.

To compare with a smooth representative, let $\omega\in\Spos$ and $L>\max_X|\omega|_\gamma$. By Corollary~\ref{cor:comparison},
\[
 \int\Tr_{A_{L,\rho_1}}\omega\,\tau_{L,\rho_1}\le n\tau_{L,\rho_1}(X) .
\]
Let $L\to+\infty$. By Lemmas~\ref{lemma:limit} and~\ref{lemma:torsion}, $\tau_{L,\rho_1}(X)\to c_{\rho_1}^{-n}$, and Fatou's lemma along a subsequence converging almost everywhere gives
\[
 c_{\rho_1}^{-n}\int\Tr_{A_{\rho_1}}\omega\,\rho_1\,\gamma^n\le nc_{\rho_1}^{-n} ;
\]
dividing by $c_{\rho_1}^{-n}$ gives item~(\ref{enum:comparison}).

To compare $c_{\rho_1}$ and $c_{\rho_2}$, we apply part~(\ref{enum:comparison}) to the smooth approximants of $A_{\rho_2}$ and use Fatou's lemma again: the endomorphism $S=A_{\rho_1}^{-1}A_{\rho_2}$ satisfies $\int\Tr S\,\rho_1\,\gamma^n\le n$. Since
\[
 \det S=\frac{c_{\rho_2}\rho_2}{c_{\rho_1}\rho_1},\qquad
 \Tr\Phi(S)=\Tr S-n-\log\det S,
\]
we obtain
\begin{align*}
 \log\frac{c_{\rho_2}}{c_{\rho_1}}+\int\Tr\Phi(S)\,\rho_1\,\gamma^n
 &\le\int\log\frac{\rho_1}{\rho_2}\,\rho_1\,\gamma^n\\
 &\le\int\Big(\frac{\rho_1}{\rho_2}-1\Big)\rho_1\,\gamma^n
 =\int\Big(\frac{\rho_1}{\rho_2}-1\Big)^2\rho_2\,\gamma^n ,
\end{align*}
where we have used $\log x\le x-1$ and the equality of the total masses. We subdivide the segment between $\rho_1$ and $\rho_2$ into $k$ equal parts. Between neighbours the last integral is $O(k^{-2})$ in either direction, since the functions on the segment have a common positive lower bound. Since $\Phi\ge0$, each successive difference of $\log c_\rho$ along the segment from $\rho_1$ to $\rho_2$ is bounded above by a constant times $k^{-2}$. Summing the $k$ differences gives $\log c_{\rho_2}-\log c_{\rho_1}\le C_{\rho_1,\rho_2}/k$, so letting $k$ tend to infinity gives $\log c_{\rho_2}\le\log c_{\rho_1}$. Reversing the segment gives the opposite inequality. Thus $c_\rho$ does not depend on $\rho$. The first inequality of the last display is then part~(\ref{enum:entropy}).

It remains to prove that $c_\rho$, which is the same for all $\rho$, equals $V$. Given $\omega\in\Spos$, we apply part~(\ref{enum:comparison}) with $\rho\,\gamma^n$ the probability volume form proportional to $\omega^n$. The inequality between arithmetic and geometric means gives
\[
 n\ge\int\Tr_{A_\rho}\omega\,\rho\,\gamma^n
 \ge n\left(\frac{\int\omega^n}{c_\rho}\right)^{1/n},
\]
so $V\le c_\rho$. Conversely $c_\rho=\int A_\rho^n$ is at most the lower limit of the integrals of the top powers of the smooth approximants, by Fatou's lemma along a subsequence converging almost everywhere.
\end{proof}

\section{Varying the volume form}
\label{sec:density}
So far $A_\rho$ is defined for smooth $\rho$. In Proposition~\ref{prop:density} we extend it by continuity to measurable $\rho$ bounded above and away from zero. Put
\[
 t=\Tr_\gamma A_\rho,\qquad
 \frac1{b_M(t)}=\frac1{1+t}+\frac1M,\qquad M\ge2,
\]
so that $\tfrac12\le b_M(t)\le M$. In Section~\ref{sec:current} we shall choose $\rho$ proportional to $b_M(t)$ and cut off $A_\rho$ in $\log b_M(t)$. We first record the uniform bounds which replace the bound $|\ALm|_\gamma\le L$:
\begin{lemma}\label{lemma:moments}
There is a constant $C$ such that, for every smooth positive $\rho$,
\[
 \int t\,\gamma^n\le C,\qquad
 \int\sum_{i<j}p_ip_j\,\gamma^n\le C,\qquad
 \int\Tr_{A_\rho}\gamma\,\rho\,\gamma^n\le C ,
\]
where $p_1,\dotsc,p_n$ are the eigenvalues of $A_\rho$ relative to $\gamma$.
\end{lemma}
\begin{proof}
For $\omega\in\Spos$, retaining the quadratic term in the integral of the top power of $(\omega+\omega_0)/2\in\Spos$ gives
\[
 \binom n2\int\omega^2\wedge\omega_0^{n-2}\le 2^n V ,
\]
with $V$ as in Proposition~\ref{prop:volume}. By the trace identity \eqref{eqn:trace}, $\int\Tr_\gamma\omega\,\gamma^n$ is the same for all $\omega\in\Spos$. Since $\omega_0\ge c\gamma$ for some $c>0$, this and the last inequality give the first two bounds with $\omega$ in place of $A_\rho$, and Fatou's lemma along smooth approximants gives them for $A_\rho$. The third bound follows from the inequality $\int\Tr_{A_\rho}\omega\,\rho\,\gamma^n\le n$ of Proposition~\ref{prop:volume} with $\omega=\omega_0$.
\end{proof}

By a \dfn{truncation} of $A_\rho$ we mean $\Psi(x,A_\rho(x))A_\rho(x)$, where $\Psi$ is a smooth scalar function supported in a compact subset of the positive definite cone in $\Lr$ over a relatively compact subset of a chart. First derivatives of $A_\rho$ are computed from truncations with $\Psi(x,b)=1$ for $b$ near $A_\rho(x)$ (compare \cite[Lemma~2.1]{BBGGPV}); this only requires Sobolev regularity of the truncations.

\begin{proposition}\label{prop:density}
Let $0<c_1\le c_2$. On the set of smooth $\rho$ with $c_1\le\rho\le c_2$, the map $\rho\mapsto A_\rho$ is uniformly continuous for convergence in measure. It therefore extends uniquely to a continuous map on the set of measurable $\rho$ with $c_1\le\rho\le c_2$; the extension satisfies
\begin{equation}\label{eqn:det}
 A_\rho^n=V\rho\,\gamma^n
\end{equation}
and the three bounds of Lemma~\ref{lemma:moments}. Furthermore, there is a constant $C$, independent of $c_1$ and $c_2$, such that for every such $\rho$ with $\log\rho\in W^{1,2}$ all truncations of $A_\rho$ belong to $W^{1,2}$, the exterior derivative $\partial A_\rho$ vanishes almost everywhere, and
\[
 \limsup_{H\to\infty}\int_{\{H<t<2H\}}|\partial\log t|_{A_\rho}^2\,\rho\,\gamma^n
 \le C .
\]
\end{proposition}
\begin{proof}
For uniform continuity, take smooth $\rho_j,\rho_j'$ with values in $[c_1,c_2]$ whose difference tends to zero in measure; neither sequence is assumed to converge. The ratio $\rho_j/\rho_j'$, which takes its values in a fixed compact subset of the positive axis, tends to one in measure. Since $\rho_j\le c_2$, bounded convergence gives
\[
 \int\log\frac{\rho_j}{\rho_j'}\,\rho_j\,\gamma^n\longrightarrow0 .
\]
By part~(\ref{enum:entropy}) of Proposition~\ref{prop:volume}, the integrals of $\Tr\Phi(A_{\rho_j}^{-1}A_{\rho_j'})$ against $\rho_j\,\gamma^n$ tend to zero as well. Since $\rho_j\ge c_1$ and $\Phi$ is bounded away from zero outside any neighbourhood of one, the eigenvalues of the relative endomorphism $A_{\rho_j}^{-1}A_{\rho_j'}$ tend to one in measure. By \eqref{eqn:relative},
\[
 |A_{\rho_j'}-A_{\rho_j}|_\gamma
 \le\Tr_\gamma A_{\rho_j}\,\max_x|x-1| ,
\]
where $x$ ranges over the eigenvalues of this relative endomorphism, and by Lemma~\ref{lemma:moments} the set where $\Tr_\gamma A_{\rho_j}>H$ has volume at most $C/H$ for every $j$. Thus $A_{\rho_j'}-A_{\rho_j}$ tends to zero in measure.

We extend the map by approximation. Measurable $\rho$ with values in $[c_1,c_2]$ are limits in measure of smooth ones with the same bounds. This follows by convolution in charts, a partition of unity and a small convex combination with a constant to restore the integral. Since measurable sections of $\Lr$ are complete for convergence in measure, the map extends uniquely; the extension is uniformly continuous and does not depend on $c_1,c_2$. Along a subsequence converging almost everywhere \eqref{eqn:det} passes to the limit, so the extension is positive definite almost everywhere, and Fatou's lemma gives the bounds on the moments.

For regularity we need approximation in $W^{1,2}$ of the logarithm. Suppose that $\log\rho\in W^{1,2}$. Mollifying $\log\rho$ in charts with a partition of unity and normalizing, we obtain smooth $\rho_j$ with values in $[c_1/c_2,c_2/c_1]$ such that $\log\rho_j\to\log\rho$ in $W^{1,2}$. In the rest of the proof $A$ denotes $A_\rho$, and $A_j$ denotes $A_{L_j,\rho_j}$, for a number $L_j\ge L_0(\rho_j)$ to be chosen; we write
\[
 t_j=\Tr_\gamma A_j,\qquad\tau_j=\tau_{L_j,\rho_j},\qquad
 I_j=I_{L_j,\rho_j} .
\]
We can choose the $L_j$ so that $A_j$ converges to $A$ in measure and
\[
 \tau_j(X)\to V^{-n},\qquad
 \sup_j I_j<\infty,\qquad
 \int_{\{t_j\le j\}}|\partial A_j|_{A_j}^2\,\tau_j\to0 .
\]
Indeed, fix $j$. By Lemma~\ref{lemma:torsion} with $H=j$, the last integral is less than $1/j$ for every sufficiently large $L_j$. By Lemma~\ref{lemma:limit}, $m(A_{L,\rho_j})$ converges to $m(A_{\rho_j})$ in $L^1(\rho_j\,\gamma^n)$ as $L\to+\infty$, where $m(A_{\rho_j})=V^{-n}$ by Proposition~\ref{prop:volume}, and $|\partial\log\rho_j|_\gamma$ is bounded. We can therefore take $L_j$ so large that the distance in measure from $A_j$ to $A_{\rho_j}$ is less than $1/j$, and $\tau_j(X),I_j$ are within $1/j$ of
\[
 V^{-n},\qquad V^{-n}\int|\partial\log\rho_j|_\gamma^2\,\rho_j\,\gamma^n .
\]
The integrals are uniformly bounded since $\log\rho_j\to\log\rho$ in $W^{1,2}$ and $\rho_j$ is bounded, whilst $A_{\rho_j}\to A$ in measure by continuity.

On compact subsets of the positive definite cone for $A_j$, the densities $\tau_j/\gamma^n$ are uniformly bounded above and away from zero. On $X$ they converge in measure to $V^{-n}\rho$ by \eqref{eqn:det}. Thus the first estimate of Proposition~\ref{prop:weighted} and the chain rule bound each truncation $\Psi(x,A_j(x))A_j(x)$ in $W^{1,2}$ uniformly in $j$. The truncations converge strongly in $L^2$ to $\Psi(x,A(x))A(x)$, so the limit belongs to $W^{1,2}$ and the derivatives converge weakly in $L^2$. The same weak convergence holds for any first derivative of the coefficients localized by a smooth cutoff $\chi(x,b)$ supported in a compact subset of the cone over a chart: we differentiate a truncation with $\Psi(x,b)=1$ near the support of $\chi$, then multiply by $\chi(x,A_j(x))$. In particular, weakly in $L^2$,
\[
 \chi(x,A_j(x))\,\partial A_j\rightharpoonup\chi(x,A(x))\,\partial A .
\]
On the other hand, the trace is bounded on the support of $\chi$, so for large $j$ the set where $\chi(x,A_j(x))$ is nonzero lies in $\{t_j\le j\}$; on it the norms $|\cdot|_{A_j}$ and $|\cdot|_\gamma$ are comparable and $\tau_j/\gamma^n$ is bounded below, uniformly in $j$. Hence the choice of the $L_j$ gives
\[
 \int\chi(x,A_j(x))^2|\partial A_j|_\gamma^2\,\gamma^n
 \le C_\chi\int_{\{t_j\le j\}}|\partial A_j|_{A_j}^2\,\tau_j
 \longrightarrow0 ,
\]
and the weak limit $\chi(x,A(x))\,\partial A$ is zero. Since $A$ is positive definite almost everywhere, letting $\chi$ exhaust the cone shows that $\partial A$ vanishes almost everywhere.

To pass to the limit in the trace estimate, fix $H\ge1$. For a positive form $b$ at a point put
\[
 \chi(b)=\xi_1(\Tr_\gamma b)\,\xi_2\Big(\frac{b^n}{\gamma^n}\Big),
\]
where $\xi_1,\xi_2$ are smooth functions with values in $[0,1]$, the first with compact support in $(H,2H)$ and the second zero near zero. Thus $\chi$ is a cutoff of the kind just considered, and its support in each fibre is a compact subset of the open set of the positive definite forms with trace strictly between $H$ and $2H$. In a chart of the partition of Section~\ref{sec:reciprocal}, with bump $\varphi=\psi^2$, identify forms with their coefficient matrices in the coordinate frame. The norm of a $(1,0)$-form relative to $A_j$ is then the flat norm of its image under the inverse square root $A_j^{-1/2}$, and this frame does not depend on $j$.  The vector valued functions
\[
 \Xi_j=\psi\,\chi(A_j)\sqrt{\frac{\tau_j}{\gamma^n}}\;
 \frac{A_j^{-1/2}\partial t_j}{t_j}
\]
satisfy
\[
 |\Xi_j|_0^2\,\gamma^n=\varphi\,\chi(A_j)^2\,|\partial\log t_j|_{A_j}^2\,\tau_j .
\]
On the support of $\chi$ the multiplier $\sqrt{\tau_j/\gamma^n}\,A_j^{-1/2}/t_j$ is bounded uniformly in $j$. After multiplication by a second cutoff of the same kind, equal to one on the support of $\chi$, it converges in measure to the same expression in $A$ and $V^{-n}\rho\,\gamma^n$. Since $\psi\,\chi(A_j)\,\partial t_j$ converges weakly in $L^2$ to $\psi\,\chi(A)\,\partial t$, so does $\Xi_j$ to the function $\Xi$ defined in the same way by $A$ and $V^{-n}\rho\,\gamma^n$. By weak lower semicontinuity of the norm in each chart, summing over the partition gives
\begin{align*}
 V^{-n}\int\chi(A)^2|\partial\log t|_A^2\,\rho\,\gamma^n
 &\le\liminf_{j\to\infty}
 \int_{\{H<t_j<2H\}}|\partial\log t_j|_{A_j}^2\,\tau_j\\
 &\le C\left(V^{-n}+\frac{\sup_j I_j}H\right),
\end{align*}
where the second inequality is Proposition~\ref{prop:weighted}. Let $\xi_1$ increase to the characteristic function of $(H,2H)$ and $\xi_2$ to that of $\R_+$; since $A$ is positive definite almost everywhere, monotone convergence gives the same bound for
\[
 V^{-n}\int_{\{H<t<2H\}}|\partial\log t|_A^2\,\rho\,\gamma^n .
\]
Letting $H$ tend to infinity at fixed $\rho$ gives the result.
\end{proof}

To estimate the derivative of the cut-off form in Section~\ref{sec:current} we need an integrated inequality for the derivative of the trace $t$. We derive it first in the smooth case. Suppose that $\rho$ and $A_\rho$ are smooth, with vanishing torsion $\partial A_\rho$ and $A_\rho^n=V\rho\,\gamma^n$. Then
\[
 \Tr_{A_\rho}(i\partial\db t)\ge\frac{|\partial t|_{A_\rho}^2}{t}
 +\Tr_\gamma(i\partial\db\log\rho)-C(1+t\Tr_{A_\rho}\gamma) .
\]
This is the classical second-order computation for the trace of a solution of a complex Monge--Ampère equation (Aubin \cite{A}, Yau \cite{Y}; for a balanced reference metric see Tosatti and Weinkove, \cite[proof of Theorem~2.1]{TW}). We now multiply by $\rho f(t)$, for a smooth nonnegative function $f$, and integrate against $\gamma^n$:
\begin{align*}
 &-\int\rho f'(t)|\partial t|_{A_\rho}^2\,\gamma^n
 =\int\rho f(t)\Tr_{A_\rho}(i\partial\db t)\,\gamma^n\\
 &\quad\ge\int\rho\,\frac{f(t)}t|\partial t|_{A_\rho}^2\,\gamma^n
 +\int\rho f(t)\Tr_\gamma(i\partial\db\log\rho)\,\gamma^n\\
 &\qquad{}-C\int\rho f(t)(1+t\Tr_{A_\rho}\gamma)\,\gamma^n\\
 &\quad=\int\rho\,\frac{f(t)}t|\partial t|_{A_\rho}^2\,\gamma^n
 -\re\int\langle\partial\log\rho,\partial(\rho f(t))\rangle_\gamma\,\gamma^n\\
 &\qquad{}-C\int\rho f(t)(1+t\Tr_{A_\rho}\gamma)\,\gamma^n .
\end{align*}
In the first equality, $\rho\,\gamma^n$ is a constant multiple of $A_\rho^n$, and $A_\rho^{n-1}$ is closed since $A_\rho$ is closed. In the last equality we integrate the term with $\log\rho$ by parts using the closedness of $\gamma^{n-1}$.

At the regularity of Proposition~\ref{prop:density} the derivatives of $A_\rho$ only exist through truncations. We first justify the calculation for $f$ with compact support, since on sets of bounded trace \eqref{eqn:det} keeps $A_\rho$ away from rank loss.

\begin{lemma}\label{lemma:compact}
There is a constant $C$ with the following property. Let $\rho$ be measurable, not necessarily smooth, bounded above and away from zero with $\log\rho\in W^{1,2}$, and let $f$ be a smooth nonnegative function on $[0,\infty)$ which is zero above some $H_0$. Then $f(t)\in W^{1,2}$ and
\begin{multline}\label{eqn:compact}
 \int\rho\left(\frac{f(t)}t+f'(t)\right)|\partial t|_{A_\rho}^2\,\gamma^n
 -\re\int\langle\partial\log\rho,\partial(\rho f(t))\rangle_\gamma\,\gamma^n\\
 \le C\int\rho f(t)(1+t\Tr_{A_\rho}\gamma)\,\gamma^n .
\end{multline}
\end{lemma}
\begin{proof}
We write $A$ for $A_\rho$. Since $f$ is smooth and zero above $H_0$, both $f(t)$ and $f'(t)$ vanish where $t\ge H_0$. On $E=\{t\le H_0\}$ the equation \eqref{eqn:det} confines $A$ to a compact subset of the positive definite cone. Take a smooth cutoff $\chi$ on the cone equal to one near this subset and supported in a larger compact subset. Locally, after multiplication by a bump in the chart, $\chi(x,A(x))$ is the $\gamma$-trace of the truncation with cutoff $\chi(x,b)/\Tr_\gamma b$ times the same bump. Thus by Proposition~\ref{prop:density} both $\chi(x,A(x))$ and $\chi(x,A(x))A(x)$ are in $W^{1,2}$. Interpolating $A$ with $\gamma$ by this cutoff gives a bounded uniformly positive form
\[
 \widehat A=\chi(x,A(x))A(x)+(1-\chi(x,A(x)))\gamma
\]
in $W^{1,2}$. Applying the same cutoff to $f(t)$ gives $f(t)$ itself, so it too belongs to $W^{1,2}$. It is zero off $E$, hence so is its differential almost everywhere.

We first compute the second derivative of the trace. In holomorphic coordinates identify the forms with their coefficient matrices, and put $\widehat t=\Tr(\gamma^{-1}\widehat A)$. On $E$ the forms $A,\widehat A$ and their traces agree to first order by locality. Write the difference of the Chern connections and the curvature with lowered index as
\[
 \Sigma_i=(\partial_i\widehat A)\widehat A^{-1}
 -(\partial_i\gamma)\gamma^{-1},\qquad
 K_{i\bar j}(\widehat A)=\partial_{\bar j}\partial_i\widehat A
 -(\partial_i\widehat A)\widehat A^{-1}\partial_{\bar j}\widehat A .
\]
Here and in the rest of the proof, every identity or inequality containing second derivatives is tested on bounded $W^{1,2}$ functions with compact support in the chart, the second derivatives acting by one integration by parts. Multiplication by bounded $W^{1,2}$ coefficients preserves this class, and products of first derivatives are integrable. Thus we can differentiate
\[
 \partial_i\widehat t=\Tr(\gamma^{-1}\Sigma_i\widehat A)
\]
by the weak product rule. Since
\[
 \partial_{\bar j}\Sigma_i
 =K_{i\bar j}(\widehat A)\widehat A^{-1}
 -K_{i\bar j}(\gamma)\gamma^{-1},
\]
we obtain
\[
 \partial_{\bar j}\partial_i\widehat t
 =\Tr(\gamma^{-1}K_{i\bar j}(\widehat A))
 -\Tr(\gamma^{-1}K_{i\bar j}(\gamma)\gamma^{-1}\widehat A)
 +\Tr(\gamma^{-1}\Sigma_i\widehat A\Sigma_j^*).
\]
We contract with $(\widehat A^{-1})_{ji}$, summing over repeated indices. On $E$ the middle term is bounded in absolute value by $Ct\Tr_A\gamma$ and the last term is at least $|\partial t|_A^2/t$. Indeed, in an $A$-unitary frame we apply the Cauchy--Schwarz inequality for the trace inner product of matrices to $\gamma^{-1/2}\Sigma_i A^{1/2}$ and $\gamma^{-1/2}A^{1/2}$ for each $i$; the squared norm of the latter is $t$. Both bounds will be multiplied by the test function $\rho f(t)$, which is zero off $E$, and this is where the sign of $f$ is needed.

To interchange the index pairs we use only the first-order closedness identities for $A_\rho$ on the truncated range. The following equality holds after testing both sides against functions $g$ of the above class for which $g$ and $dg$ are zero almost everywhere off $E$:
\[
 K_{i\bar j}(\widehat A)_{kl}=K_{k\bar l}(\widehat A)_{ij}.
\]
Indeed, the quadratic terms agree on $E$ since $\partial A$ and its conjugate vanish there by Proposition~\ref{prop:density}, that is, $\partial_iA_{kl}=\partial_kA_{il}$ almost everywhere. The difference of the second derivatives is
\[
 \partial_{\bar j}(\partial_i\widehat A_{kl}-\partial_k\widehat A_{il})
 +\partial_k(\partial_{\bar j}\widehat A_{il}-\partial_{\bar l}\widehat A_{ij}),
\]
since mixed derivatives commute on these test functions by density in $W^{1,2}_0$. After the integration by parts, each parenthesis is multiplied by a derivative of $g$, which is zero almost everywhere off $E$, whilst the parenthesis itself vanishes on $E$. Hence this difference annihilates $g$.

Finally we integrate by parts in the contracted identity, testing against $\rho f(t)\,\gamma^n$ using a partition of unity. The test functions including the matrix factors and the volume density are products of $f(t)$ with bounded $W^{1,2}$ functions. They are zero off $E$, hence so are their differentials almost everywhere, and the interchange applies. Thus the first term on the right becomes
\[
 (\gamma^{-1})_{lk}\Tr(\widehat A^{-1}K_{k\bar l}(\widehat A))
 =(\gamma^{-1})_{lk}\partial_{\bar l}\partial_k\log\det\widehat A .
\]
On $E$ the first derivatives of $\log\det\widehat A$ are those of $\log\rho+\log\det\gamma$ by \eqref{eqn:det}. The Hessian of $\log\det\gamma$ is bounded on the support of each partition function. For the term with $\log\rho$ we integrate by parts;  balancedness is used here, in the guise of $(\det\gamma)\gamma^{-1}$ being divergence free.

On the left, $(\rho\,\gamma^n/\lambda)\widehat A^{-1}$ agrees on $E$ to first order with a constant multiple of the adjugate of $\widehat A$. Since $\db\widehat A$ vanishes there, the product rule for $\widehat A^{n-1}$ shows that the adjugate is divergence free,
\[
 \sum_j\partial_{\bar j}\operatorname{adj}(\widehat A)_{ji}=0 ,
\]
almost everywhere on $E$. In both integrations the derivatives of the partition functions cancel on summing, since the pairings are intrinsic. Thus the left-hand side gives $-\int\rho f'(t)|\partial t|_A^2\,\gamma^n$ and, taking real parts, we obtain \eqref{eqn:compact}.
\end{proof}

We now extend the inequality to the test functions $h(t)/(1+t)$, which do not have compact support; this is the form used in Section~\ref{sec:current}:
\begin{lemma}\label{lemma:weak}
There is a constant $C$ with the following property. Let $\rho$ be measurable, bounded above and away from zero with $\log\rho\in W^{1,2}$, and let $h$ be a smooth, bounded, nonnegative and nondecreasing function on $[0,\infty)$ such that $(1+t)h'(t)$ is bounded. Then $\rho h(t)/(1+t)\in W^{1,2}$ and
\begin{multline*}
 \int\rho\left(\frac{h(t)}{t(1+t)^2}+\frac{h'(t)}{1+t}\right)
 |\partial t|_{A_\rho}^2\,\gamma^n\\
 {}-\re\int\left\langle\partial\log\rho,
 \partial\Big(\frac{\rho h(t)}{1+t}\Big)\right\rangle_\gamma\,\gamma^n
 \le C\norm h_\infty .
\end{multline*}
\end{lemma}
\begin{proof}
We write $A$ for $A_\rho$. We apply the inequality \eqref{eqn:compact} of Lemma~\ref{lemma:compact} to the product of $h(t)/(1+t)$ with a cutoff $\xi(t/H)$, which vanishes for $t\ge2H$, and let $H$ tend to infinity. Recall that $\xi$ is smooth and nonincreasing, equals one on $(-\infty,1]$ and vanishes on $[2,\infty)$. Put
\[
 f=\frac h{1+t},\qquad f_H=\xi(t/H)f\quad(H\ge1).
\]
Since $h$ is nonnegative, so is $f_H$, which is therefore an admissible test function in \eqref{eqn:compact}. By the hypothesis on $h$, both $|f'|$ and the derivative of $\xi(t/H)$ times $f$ are at most $C_h/(1+t)^2$, the latter being supported where $H<t<2H$. Since $|\partial t|_\gamma^2\le t|\partial t|_A^2$, the chain rule for truncations gives on each set $\{R<t<2R\}$ with $R\ge1$
\[
 |\partial(f_H(t))|_\gamma^2
 \le C_h\frac{t^3}{(1+t)^4}|\partial\log t|_A^2
 \le\frac{C_h}R|\partial\log t|_A^2 ,
\]
uniformly in $H$. At fixed $\rho$, the limit superior in Proposition~\ref{prop:density} gives a threshold $H_1\ge1$ that may depend on $\rho$. Take $C$ to be the constant of the proposition, which is independent of $\rho$, plus one. Since $\gamma^n$ and $\rho\,\gamma^n$ are comparable at fixed $\rho$, we obtain
\begin{equation}\label{eqn:shell}
 \int_{\{R<t<2R\}}|\partial\log t|_A^2\,\rho\,\gamma^n\le C,\qquad
 \int_{\{R<t<2R\}}|\partial(f_H(t))|_\gamma^2\,\gamma^n\le\frac{C_{\rho,h}}R
\end{equation}
for all $R\ge H_1$ and $H\ge1$. For $H'>H\ge H_1$ the functions $f_{H'}(t)$ and $f_H(t)$ agree where $t\le H$. Summing \eqref{eqn:shell} over $R=2^jH$, $j\ge0$, bounds the squared $L^2$ norm of the differential of their difference by $C_{\rho,h}/H$; the sets $\{t=2^jH\}$ contribute nothing, since $dt$ vanishes almost everywhere on them. As $f_H(t)$ converges uniformly to $f(t)$, it follows that $f(t)\in W^{1,2}$ and $f_H(t)\to f(t)$ strongly in $W^{1,2}$. The same holds after multiplication by $\rho$, which is bounded and in $W^{1,2}$.

We now apply \eqref{eqn:compact} to $f_H$. We have
\[
 \frac{f_H(t)}t+f_H'(t)
 =\xi(t/H)\left(\frac{h}{t(1+t)^2}+\frac{h'}{1+t}\right)
 +\frac{\xi'(t/H)h}{H(1+t)}.
\]
The second summand, which differentiates the cutoff, is nonpositive, since $\xi$ is nonincreasing and $h$ is nonnegative. We move its contribution to the right-hand side of \eqref{eqn:compact} and bound its absolute value. It is supported in $\{H<t<2H\}$, where $t^2/(H(1+t))\le2$; for $H\ge H_1$ we obtain by \eqref{eqn:shell}
\[
 \int\rho\,\frac{|\xi'(t/H)|\,h}{H(1+t)}\,|\partial t|_A^2\,\gamma^n
 \le2\norm{\xi'}_\infty\norm h_\infty
 \int_{\{H<t<2H\}}|\partial\log t|_A^2\,\rho\,\gamma^n
 \le C\norm h_\infty .
\]
The right-hand side of \eqref{eqn:compact} has the same bound by Lemma~\ref{lemma:moments}. Hence
\begin{multline*}
 \int\rho\,\xi(t/H)\left(\frac{h}{t(1+t)^2}+\frac{h'}{1+t}\right)
 |\partial t|_A^2\,\gamma^n\\
 {}-\re\int\langle\partial\log\rho,\partial(\rho f_H(t))\rangle_\gamma\,\gamma^n
 \le C\norm h_\infty .
\end{multline*}
Let $H$ tend to infinity. In the first term the coefficient in parentheses is nonnegative, since both $h$ and $h'$ are, and $\xi(t/H)$ increases to one, since $\xi$ is nonincreasing; thus the integrand increases and monotone convergence applies. The second term converges by strong convergence in $W^{1,2}$. The constants $C_{\rho,h}$ do not enter the final bound.
\end{proof}

\section{A closed positive current}
\label{sec:current}
We seek $\rho$ proportional to $b_M(t)$. Since $t=\Tr_\gamma A_\rho$ and $A_\rho$ is determined by $\rho$, this is a fixed-point condition on $\rho$. We apply Schauder's theorem on a set of weights on which the $L^2$ norm of $\partial\log\rho$ is bounded:
\begin{lemma}\label{lemma:choice}
For each $M\ge2$ there exists a measurable $\rho$, not necessarily smooth, bounded above and away from zero, with $\log\rho\in W^{1,2}$, such that
\[
 \rho=\frac{b_M(\Tr_\gamma A_\rho)}
 {\int_X b_M(\Tr_\gamma A_\rho)\,\gamma^n},
\]
where $A_\rho$ is the limit of Proposition~\ref{prop:density}.
\end{lemma}
\begin{proof}
For real $v\in W^{1,2}$ with $-\log2\le v\le\log M$, let $\sigma=e^v$ be a trial weight with integral $Z=\int_X\sigma\,\gamma^n$. Put
\[
 \rho=\frac{\sigma}{Z},\quad t=\Tr_\gamma A_\rho,\quad
 w=\frac{\sigma}{b_M(t)},\quad
 \mathcal F(v)=v+\frac{1-w}{8M^2}.
\]
Thus, writing $A=A_\rho$, we have $w=\sigma/(1+t)+\sigma/M$. The fixed points of $\mathcal F$ are exactly the functions $v$ for which $w$ is identically one, that is, the solutions of the equation $\sigma=b_M(t)$. The map $\mathcal F$ preserves the pointwise bounds. Indeed, at each point and for fixed $t$ the function
\[
 v\longmapsto v+\frac{1-e^v/b_M(t)}{8M^2}
\]
is increasing on $[-\log2,\log M]$ and maps the endpoints into this interval.

We measure forms with $\gamma$ and put
\[
 \mathcal D=\int\frac{\sigma|\partial t|_A^2}{t(1+t)^2}\,\gamma^n
 +\int\frac{\sigma}M|\partial v|_\gamma^2\,\gamma^n .
\]
Denote by $C_0$ the constant $C$ of Lemma~\ref{lemma:weak}. We apply the lemma with $h=1$ to $\rho=\sigma/Z$ and multiply the inequality by $Z$. Since $\partial\log\rho=\partial v$, adding the contribution of $\sigma/M$ gives $w\in W^{1,2}$ and
\[
 \re\int\langle\partial v,\partial w\rangle_\gamma\,\gamma^n
 \ge\mathcal D-C_0Z .
\]
By locality on sets of bounded trace,
\[
 \partial w=w\,\partial v-\frac{\sigma}{(1+t)^2}\,\partial t .
\]
Since
\[
 w\le2\sigma,\qquad\sigma\le M,\qquad
 |\partial t|_\gamma^2\le t|\partial t|_A^2 ,
\]
the squared norms of these two terms are at most $4M^2$ times the second integral in $\mathcal D$ and $M$ times the first, so
\[
 \norm{\partial w}_{L^2(\gamma^n)}^2\le 8M^2\mathcal D .
\]
Thus, on expanding the square, the mixed term absorbs the contribution of $\norm{\partial w}_{L^2(\gamma^n)}^2$:
\[
 \begin{aligned}
 \norm{\partial\mathcal F(v)}_{L^2(\gamma^n)}^2
 &\le\norm{\partial v}_{L^2(\gamma^n)}^2-\frac{\mathcal D}{8M^2}
 +\frac{C_0Z}{4M^2}\\
 &\le \left(1-\frac{1}{16M^3}\right)\norm{\partial v}_{L^2(\gamma^n)}^2
 +\frac{C_0}{4M} ,
 \end{aligned}
\]
where the last step only uses
\[
 Z\le M,\qquad\mathcal D\ge\frac{\norm{\partial v}_{L^2(\gamma^n)}^2}{2M} .
\]

The right-hand side is at most $4C_0M^2$ when $\norm{\partial v}_{L^2(\gamma^n)}^2$ is. It follows that $\mathcal F$ maps the set
\[
 \{v\in W^{1,2}\mid -\log2\le v\le\log M,\
 \norm{\partial v}_{L^2(\gamma^n)}^2\le4C_0M^2\}
\]
into itself. This is a nonempty compact convex subset of real $L^2(\gamma^n)$ by Rellich's theorem. On the weights with $\tfrac12\le\sigma\le M$, normalization is continuous in measure by bounded convergence and gives $\rho$ with values in $[1/(2M),2M]$. Thus Proposition~\ref{prop:density} gives continuity of $w$ in measure, hence of $\mathcal F$ in $L^2$ by boundedness. By Schauder's theorem every continuous self-map of such a set has a fixed point. There $\sigma=b_M(t)$, and normalizing gives $\rho=b_M(t)/Z$ as in the statement.
\end{proof}

At the fixed point of Lemma~\ref{lemma:choice}, $\log\rho$ differs from $\log b_M(t)$ by a constant. Thus Lemma~\ref{lemma:weak} controls the derivative of a cutoff in $\log b_M(t)$:
\begin{proposition}\label{prop:current}
$X$ admits a closed positive $(1,1)$-current $T$ with $\int_X(T_{\ac})^n>0$.
\end{proposition}
\begin{proof}
Take $\rho$ as in Lemma~\ref{lemma:choice}; we write $A$ for $A_\rho$. Since $b_M(t)\le1+t$, the first bound of Lemma~\ref{lemma:moments}, which holds for this $\rho$ by Proposition~\ref{prop:density}, gives
\[
 \int b_M(t)\,\gamma^n\le\int(1+t)\,\gamma^n\le C
\]
with $C$ independent of $M$; hence the constant $\rho/b_M(t)$ is at least $1/C$. Put
\[
 h(t)=\log(2b_M(t)),
\]
so that
\[
 dh(t)=d\log\rho,\qquad\frac\rho{1+t}=\frac{\rho}{b_M(t)}-\frac\rho M .
\]
As a function on $[0,\infty)$, $h$ is smooth with
\[
 0\le h\le\log(2M),\qquad 0\le(1+t)h'(t)=\frac{b_M(t)}{1+t}\le1 .
\]
On sets of bounded trace, \eqref{eqn:det} confines $A$ to a compact subset of the positive definite cone: the bound on the trace bounds the eigenvalues of $A$ relative to $\gamma$ above, and their product $V\rho$ is bounded away from zero. Applying the chain rule to truncations and exhausting these sets gives almost everywhere
\begin{gather*}
 \partial\log\rho=\frac{b_M(t)}{(1+t)^2}\,\partial t,\qquad
 \frac{\rho h'(t)}{1+t}|\partial t|_A^2
 =\frac{\rho}{b_M(t)}\,(1+t)|\partial\log\rho|_A^2,\\
 \partial\Big(\frac{\rho h(t)}{1+t}\Big)
 =\Big(\frac\rho{1+t}-\frac{h(t)\rho}M\Big)\partial\log\rho .
\end{gather*}
In the inequality of Lemma~\ref{lemma:weak} we drop the nonnegative term containing $h/(t(1+t)^2)$. Since the coefficient of $\partial\log\rho$ in the last formula is at most $\rho/b_M(t)$, dividing by this constant, bounded away from zero independently of $M$, gives
\[
 \int\big((1+t)|\partial\log\rho|_A^2-|\partial\log\rho|_\gamma^2\big)\,\gamma^n
 \le C\log(2M).
\]
In a $\gamma$-unitary frame diagonalizing $A$, with eigenvalues $p_1,\dotsc,p_n$, write $\partial_l\log\rho$ for the coefficients of $\partial\log\rho$ in the dual coframe. Discarding the nonnegative $|\partial\log\rho|_A^2$, we obtain from the last bound
\begin{equation}\label{eqn:offdiagonal}
 \int\sum_{l\ne j}\frac{p_j}{p_l}|\partial_l\log\rho|^2\,\gamma^n
 =\int\big(t|\partial\log\rho|_A^2-|\partial\log\rho|_\gamma^2\big)\,\gamma^n
 \le C\log(2M).
\end{equation}

For each integer $k\ge1$ take $M=e^{3k}$ and denote by $\rho_k$, $A_k$, $t_k$ the corresponding $\rho$, $A$ and $t$. In what follows $b_M$ always refers to this choice of $M$ for each $k$. Recall that $\xi$ is the smooth nonincreasing function on $\R$, equal to one on $(-\infty,1]$ and zero on $[2,\infty)$, fixed in Section~\ref{sec:volume}. Put
\[
 \chi_k=\xi\Big(\frac{\log b_M(t_k)}k\Big),\qquad T_k=\chi_k A_k .
\]
On the support of $\chi_k$ we have $\log b_M(t_k)\le2k$, hence $b_M(t_k)/M\le e^{-k}$. The trace is bounded there, since the definition of $b_M$ gives
\[
 \frac1{1+t_k}=\frac1{b_M(t_k)}-e^{-3k}\ge e^{-2k}(1-e^{-k}) .
\]
Moreover, since $b_M(t_k)\ge\tfrac12$ and $\rho_k/b_M(t_k)$ is bounded away from zero, we have
\[
 A_k^n=V\rho_k\,\gamma^n\ge c\,\gamma^n
\]
with $c>0$ independent of $k$.

We realize $T_k$ locally as a truncation of $A_k$. To keep the support of the cutoff away from rank loss on the whole positive cone, we include a cutoff in the determinant. By the lower bound just proved, this factor equals one near $A_k(x)$ for almost every $x$, so it leaves $T_k$ unchanged. For a positive form $b$ at a point $x$ put
\[
 \Psi_k(x,b)=\xi\Big(\frac{\log b_M(\Tr_\gamma b)}k\Big)\,
 \Big(1-\xi\Big(\frac{4b^n}{c\,\gamma^n}\Big)\Big).
\]
The second factor is zero where $b^n\le(c/4)\gamma^n$ and one where $b^n\ge(c/2)\gamma^n$. On the support of $\Psi_k$ the trace is bounded above, as we have just seen, and the determinant relative to $\gamma$ is bounded below. For fixed $k$, the support in each fibre is therefore a compact subset of the open positive definite cone. Thus $\Psi_k$ extends smoothly by zero to the whole bundle $\Lr$, and for each function $\varphi$ of a partition of unity subordinate to the atlas
\[
 \varphi\,\Psi_k(x,A_k(x))A_k(x)=\varphi T_k
\]
almost everywhere, since the second factor is one. The left-hand side is a truncation of $A_k$. By Proposition~\ref{prop:density}, $T_k$ belongs to $W^{1,2}$. The second factor is constant near the value of $A_k^n/\gamma^n$ almost everywhere, so it does not contribute to the derivative; since $\partial A_k$ vanishes,
\[
 \partial T_k=\partial\chi_k\wedge A_k
 =\frac{\xi'((\log b_M(t_k))/k)}k\,\partial\log\rho_k\wedge A_k .
\]
At a point, take a $\gamma$-unitary coframe $\{e^1,\dotsc,e^n\}$ diagonalizing $A_k$, and write $\partial_l\chi_k$ for the coefficients of $\partial\chi_k$. Then
\[
 A_k=i\sum_jp_j\,e^j\wedge\bar e^j,\qquad
 \partial\chi_k\wedge A_k
 =i\sum_{l\ne j}p_j\,\partial_l\chi_k\,e^l\wedge e^j\wedge\bar e^j,
\]
and the forms $e^l\wedge e^j\wedge\bar e^j$ with $l\ne j$ are orthonormal. Hence $|\partial T_k|_\gamma$ is at most the sum of the $p_j|\partial_l\chi_k|$ with $l\ne j$. The Cauchy--Schwarz inequality, \eqref{eqn:offdiagonal} and the bound for $\int\sum_{i<j}p_ip_j\,\gamma^n$ in Lemma~\ref{lemma:moments} give
\[
 \norm{dT_k}_{L^1(\gamma^n)}\le\frac C k
 \left(\int\sum_{l\ne j}\frac{p_j}{p_l}
 |\partial_l\log\rho_k|^2\,\gamma^n\right)^{1/2}
 \left(\int\sum_{l\ne j}p_lp_j\,\gamma^n\right)^{1/2}
 \le\frac C{\sqrt k} .
\]
The bound for $\int t_k\,\gamma^n$ in the same lemma bounds the masses of the $T_k$ with respect to $\gamma$, so a subsequence converges weakly to a positive current $T$, which is closed.

By the same bound, we can fix $H$ so large that the set $\{t_k\le H\}$ has volume at least $\tfrac12$ for every $k$. On this set $\log b_M(t_k)\le\log(1+H)$, so $\chi_k$ equals one as soon as $k\ge\log(1+H)$. Moreover every eigenvalue of $A_k$ relative to $\gamma$ is at most $H$ there, and $A_k^n\ge c\,\gamma^n$ bounds the smallest one below by $c_H>0$. Hence, for large $k$,
\[
 T_k\ge c_H\,\one_{\{t_k\le H\}}\,\gamma .
\]
The sets $\{t_k\le H\}$ may vary with $k$. We pass to a further subsequence along which their characteristic functions converge weakly in $L^2(\gamma^n)$ to a function $f$; then $0\le f\le1$ and $\int f\,\gamma^n\ge\tfrac12$. Testing against smooth positive forms shows that the current $T-c_Hf\,\gamma$ is positive. So is its absolutely continuous part, that is, $T_{\ac}\ge c_Hf\,\gamma$ almost everywhere. The determinant is monotone on semipositive forms, and $\gamma^n$ is a probability measure, so Jensen's inequality gives
\[
 \int_X(T_{\ac})^n\ge c_H^n\int f^n\,\gamma^n
 \ge c_H^n\Big(\int f\,\gamma^n\Big)^n
 \ge\frac{c_H^n}{2^n}>0 .
 \qedhere
\]
\end{proof}

The criterion of Boucksom, Guedj and Lu for membership in the Fujiki class $\mathcal C$ requires positive integral of the non-pluripolar top power $\langle T^n\rangle$. To use Proposition~\ref{prop:current} we show, in the proof of the following lemma, that $\langle T^n\rangle$ dominates the ordinary determinant measure $(T_{\ac})^n$.
\begin{lemma}\label{lemma:fujiki}
Suppose that $\int_X\omega^n$ is bounded on $\Spos$ and that $X$ carries a closed positive $(1,1)$-current $T$ with $\int_X(T_{\ac})^n>0$, where $(T_{\ac})^n$ is the ordinary top power of the form of Lebesgue densities of $T$. Then $X$ belongs to the Fujiki class $\mathcal C$.
\end{lemma}
\begin{proof}
\emergencystretch=3em Let $f$ be a smooth real function with $\omega_0+i\partial\db f\ge0$, and let $0<\delta<1$. Taking $v=\tfrac i2(1-\delta)\db f$ in the definition of $\Spos$ gives the form
\[
 \omega_0+(1-\delta)\,i\partial\db f
 =\delta\omega_0+(1-\delta)(\omega_0+i\partial\db f),
\]
which is positive. Letting $\delta$ decrease to zero, we see that the bound on $\Spos$ also holds for the integral of the top power of the semipositive form $\omega_0+i\partial\db f$. The supremum of these integrals over all such smooth $f$ is the upper volume of $\omega_0$. Finiteness for one Hermitian reference form, here $\omega_0$, is precisely the bounded mass property (\cite[Definitions 1.16--1.17]{BGL}), which is assumed throughout \cite[Section~2.2]{BGL}; the results cited below apply. Under this hypothesis, $X$ is in the Fujiki class $\mathcal C$ if it carries a closed positive $(1,1)$-current $T$ with $\int_X\langle T^n\rangle>0$ (\cite[Corollary 3.23, (ii) $\Rightarrow$ (i)]{BGL}). It remains to compare the two top powers.

Write
\[
 T=\theta+i\partial\db\varphi
\]
with $\theta$ a smooth real $(1,1)$-form, closed since $T$ is, and $\varphi$ a distribution (\cite[Lemma~1.4]{BGL}); since $T$ is positive, $\varphi$ is quasi-\hspace{0pt}plurisubharmonic. On a coordinate ball $\theta=i\partial\db\varphi_0$ with $\varphi_0$ smooth, so
\[
 T=i\partial\db\psi,\qquad\psi=\varphi+\varphi_0,
\]
with $\psi$ plurisubharmonic. On smaller balls $\varphi_0$ is bounded, and the mollifications $\psi_j$ of $\psi$ by a nonnegative radial kernel are smooth and decrease to $\psi$. For $k>0$ the locally bounded plurisubharmonic functions $\max(\psi_j,-k)$ decrease to $\max(\psi,-k)$, so their Monge--Ampère measures converge weakly (\cite[Theorem 2.1]{BT}). On the open set $\{\psi_j>-k\}$ these are the smooth top powers. Since $\psi_j\downarrow\psi$, we have $\psi_j>-k$ wherever $\psi>-k$. The coefficients of $i\partial\db\psi_j$ are the radial averages of the coefficient measures of $T$, since differentiation commutes with convolution. By differentiation of measures they converge almost everywhere to the coefficients of $T_{\ac}$. Thus by continuity of the determinant the densities of the smooth top powers converge almost everywhere on $\{\psi>-k\}$ to those of $(T_{\ac})^n$. Denoting by $\one_E$ the characteristic function of a set $E$, Fatou's lemma against nonnegative tests gives
\[
 (i\partial\db\max(\psi,-k))^n\ge \one_{\{\psi>-k\}}(T_{\ac})^n .
\]

We claim that the left-hand side agrees with $\langle T^n\rangle$ on $\{\psi>-k\}$. Put $k_0=k+\sup|\varphi_0|$, so that $\{\psi>-k\}\subset\{\varphi>-k_0\}$. On the strict superlevel set $\{\varphi>-k_0\}$ we can compute the non-pluripolar product $\langle T^n\rangle$ by truncating $\varphi$ at $-k_0$, since the truncation agrees with $\varphi$ there. Thus we obtain the top power of $\theta+i\partial\db\max(\varphi,-k_0)$ by plurifine locality and agreement with the Bedford--Taylor product for bounded potentials (\cite[Theorem 2.2(i)--(ii)]{BGL}). On the ball this current and $i\partial\db\max(\psi,-k)$ are $i\partial\db$ of the bounded functions
\[
 \varphi_1=\varphi_0+\max(\varphi,-k_0),\qquad
 \varphi_2=\max(\psi,-k) .
\]
They agree on $\{\psi>-k\}$, where both equal $\psi$, and this set is plurifine open. Adding a multiple of $|z|^2$ which makes both plurisubharmonic, applying plurifine locality in each degree and expanding, we see that the top powers agree on $\{\psi>-k\}$ (\cite[Section~2.1]{BGL}). This proves the claim. Since $\psi$ is finite almost everywhere, letting $k$ tend to infinity gives $\langle T^n\rangle\ge(T_{\ac})^n$.
\end{proof}

The two conditions of Lemma~\ref{lemma:fujiki} are satisfied by Propositions~\ref{prop:volume} and~\ref{prop:current}; thus, $X$ belongs to the Fujiki class $\mathcal C$ and is Kähler by Chiose's theorem, completing the proof of Theorem~A.

\medskip
\textbf{AI declaration} The proof presented here was discovered by Astra 6 and Astra 6.3, then both expanded and simplified with Fable 5.2; Opus 5.5 was used to identify presentation gaps and check correctness. After \cite{RT} and \cite{CZ} appeared, we stopped attempts at simplifying the proofs and only used agentic work to assist us in writing; the results of this paper can therefore be regarded as independent.

\medskip
\small\noindent Dipartimento di Matematica, Università di Pisa, largo Bruno Pontecorvo 5, 56127 Pisa, Italy.\\

\end{document}